\documentclass[12pt,reqno]{article}
\usepackage[usenames]{color}
\usepackage{subcaption}
\usepackage{amssymb}
\usepackage{amsmath}
\usepackage{amsthm}
\usepackage{amsfonts}
\usepackage{amscd}
\usepackage{graphicx}
\usepackage{tikz}
\usetikzlibrary{automata, positioning}
\usepackage{enumitem}
\usepackage{mathtools}
\usepackage{geometry}
\usepackage{bm} 
\usetikzlibrary{automata, positioning, arrows.meta}

\usepackage[colorlinks=true,
linkcolor=webgreen,
filecolor=webbrown,
citecolor=webgreen]{hyperref}

\definecolor{webgreen}{rgb}{0,.5,0}
\definecolor{webbrown}{rgb}{.6,0,0}

\usepackage{color}
\usepackage{fullpage}
\usepackage{float}
\usepackage{hyperref}

\usepackage{graphics}
\usepackage{latexsym}
\usepackage{epsf}

\usepackage{hyperref,xcolor}
\usepackage[T1]{fontenc}
\usepackage{pdfsync}
\usepackage{yfonts}      
\usepackage{tcolorbox}   
\usepackage{lipsum} 
\usepackage{appendix}
\newcommand{\seqnum}[1]{\href{https://oeis.org/#1}{\textcolor{red} {\underline{#1}}}}

\begin{document}


\theoremstyle{plain}
\newtheorem{theorem}{Theorem}
\newtheorem{corollary}[theorem]{Corollary}
\newtheorem{lemma}[theorem]{Lemma}
\newtheorem{proposition}[theorem]{Proposition}
\newtheorem{remarks}[theorem]{Remarks}

\theoremstyle{definition}
\newtheorem{definition}[theorem]{Definition}
\newtheorem{example}[theorem]{Example}
\newtheorem{conjecture}[theorem]{Conjecture}

\theoremstyle{remark}
\newtheorem{remark}[theorem]{Remark}

        \newcommand{\Gandhar}[1]{\marginpar{\small \raggedright \textcolor{purple}{{\bfseries Gandhar:} #1}}}
        \newcommand{\gandhar}[1]{\textcolor{purple}{ #1}}
\begin{center}
\vskip 1cm{\LARGE\bf On hiccup sequences with more than two gaps
}
\vskip 1cm
\large
Beno\^it Cloitre\\
19 rue Louise Michel\\92300 Levallois-Perret\\France\\
\href{mailto:email}{\tt benoit.cloitre@proton.me} \\
{\small
\href{https://orcid.org/0009-0001-6778-153X}{ORCID: 0009-0001-6778-153X}}\\
\vskip 0.2cm
\large
Robbert Fokkink\\
Technical University Delft\\ Faculty of Mathematics\\ Mekelweg 4, 2628CD\\
The Netherlands\\
\href{mailto:email}{\tt r.j.fokkink@tudelft.nl} \\
{\small
\href{https://orcid.org/0000-0001-8347-4110}{ORCID: 0000-0001-8347-4110}}\\
\vskip 0.2cm
Gandhar Joshi\\
School of Mathematics and Statistics\\ 
The Open University\\
Walton Hall\\
Milton Keynes, MK7 6AA\\ 
UK\\
\href{mailto:gandhar.joshi@open.ac.uk}{\tt gandhar.joshi@open.ac.uk}\\
{\small
\href{https://orcid.org/0000-0002-6960-182X}{ORCID: 0000-0002-6960-182X}}\\
\vskip 0.2cm
Dan Rust\\
School of Mathematics and Statistics\\ 
The Open University\\
Walton Hall\\
Milton Keynes, MK7 6AA\\ 
UK\\
\href{mailto:dan.rust@open.ac.uk}{\tt dan.rust@open.ac.uk}\\
{\small
\href{https://orcid.org/0000-0002-6467-4050}{ORCID: 0000-0002-6467-4050}}
\end{center}

\vskip .2 in
\begin{abstract}
A hiccup sequence is generated by a finite decision tree
that determines each gap by testing membership among the
terms already generated. Extending our earlier work on
two-gap sequences, we study six examples with three gap
sizes and construct a substitution for each. More
generally, we prove that the indicator word is morphic
if the vertices prescribing gap $1$ in the associated
de Bruijn graph induce an acyclic subgraph.  In the reverse direction, we
obtain explicit hiccup rules for even Dumont--Thomas numbers in
an Arnoux--Rauzy family, including Tribonacci.
\end{abstract}

\section{Introduction}

A \emph{hiccup sequence with two gaps} starts at an integer
$a_1$ and is defined recursively by
\[
a_{n+1}=a_n+h_n.
\]
For a fixed integer $j$, the gap $h_n$ is chosen between
two distinct positive integers according to whether
$n-j$ belongs to the set $A_n=\{a_1,\ldots,a_n\}$ of terms
already generated.

For example, the \emph{even Zeckendorf numbers} are the
positive integers whose Zeckendorf expansion ends in
$0$~\cite{zeckendorf1972}. They begin
\begin{equation}\label{eq:zeckendorf-hiccup}
2,3,5,7,8,10,11,13,15,16,18,20,21,23,24,26,28,29,31,32,\ldots.
\end{equation}
Starting at $a_1=2$, their gaps are given by
\[
h_n=
\begin{cases}
2, & n\in A_n,\\
1, & n\notin A_n.
\end{cases}
\]

They are the positive terms of \seqnum{A022342} in the OEIS, one of many variations on Wythoff sequences~\cite{barcena2026, renard2026}. Two-gap hiccup rules also arise unexpectedly from a sieve that produces the Wythoff pair and Fraenkel's complementary partitions~\cite{cloitre2026sieve}.
\medbreak
The \emph{indicator word} of a sequence has a $1$ at each
position belonging to the sequence and a $0$ elsewhere.
A \emph{substitution} is a non-erasing word morphism.
An infinite word is \emph{purely morphic} if it is a fixed
point of a substitution, and \emph{morphic} if it is the
image of such a fixed point under a letter-to-letter coding.
We call a hiccup sequence morphic if its indicator word
is morphic. 

In previous work~\cite{cloitre2025,fokkink2026}, we showed
that if the first term of a hiccup sequence with two gaps
is smaller than its larger gap, then its indicator word
is purely morphic. If, in addition, the two gaps differ
by $1$, the indicator word is Sturmian.
Here we allow three or more gap sizes and give a sufficient
condition for morphicity in terms of the decision tree.
We also ask when a substitution gives rise to a hiccup
sequence, and answer this question for the even
Dumont--Thomas numbers~\cite{dumont1989} of Tribonacci and a family of
Arnoux--Rauzy substitutions.
\medbreak
More generally, the gap may take values in a finite set $H$
of positive integers,
and depend on several membership tests. At step $n$, we test
which of the integers $n-j$, for $j$ in a fixed finite set $J$,
belong to $A_n=\{a_1,\ldots,a_n\}$.
Write $J_n=\{n-j:j\in J\}$ for the integers tested at step $n$.
The rule uses membership in the prefix $A_n$. An integer in
$J_n$ that is absent from $A_n$ may appear in a later prefix
$A_m$, with $m>n$. Its test at step $n$ still gives a negative
answer.

For example, take $a_1=1$ and let
\[
h_n=
\begin{cases}
3, & n+1\notin A_n,\\
2, & n+1\in A_n \text{ and } n-2\notin A_n,\\
1, & \text{otherwise}.
\end{cases}
\]
This gives the three-gap sequence
\begin{equation}\label{hic1}
1,4,7,8,11,14,15,17,20,23,24,27,30,31,\ldots.
\end{equation}

We show that this sequence is obtained from Kimberling's
\seqnum{A286060} by deleting its second term, $2$. Kimberling
defines his sequence by the positions of the zeros in the
limiting word obtained from $00$ by the rewriting rules
$00\mapsto001$ and $1\mapsto011$. We relate this construction
to a substitution of Bombieri and Taylor~\cite{bombieri1986} and
use the connection to verify conjectures of Kimberling about
the sequence.

Kimberling entered several other sequences in the OEIS
in June 2017, all arising from rewriting rules involving
$00$ and $1$. These include
\seqnum{A284932}, \seqnum{A286939}, \seqnum{A287372},
\seqnum{A288106}, \seqnum{A288216}, \seqnum{A288223},
\seqnum{A288226}, \seqnum{A288314}, \seqnum{A288381},
\seqnum{A288462}, \seqnum{A288478}, \seqnum{A288600},
\seqnum{A288633}, \seqnum{A288729}, and \seqnum{A288859}.
For \seqnum{A288462}, Dvořáková et al.~\cite{dvorakova2026}
proved Kimberling's conjectures by relating the sequence
to the Tribonacci word and using the automatic theorem
prover \texttt{Walnut}~\cite{shallit2022}.
\medbreak
For a second example, start at $a_1=1$ and set
\[
h_n=
\begin{cases}
3, & n\in A_n,\\
2, & n\notin A_n \text{ and } n-1\notin A_n,\\
1, & \text{otherwise}.
\end{cases}
\]
This gives
\begin{equation}\label{hic2}
1,4,5,7,10,13,14,17,18,20,23,24,26,29,32,\ldots,
\end{equation}
the numbers that occur twice in the Hofstadter $H$-sequence
\seqnum{A005374}. They form \seqnum{A202342} in the OEIS.
For recent work on the $H$-sequence, see
\cite{letouzey2026,renard2026}.

These are also the positions of $a$, counted from $1$, in
the fixed point $\omega=w_1w_2\cdots$ of
$a\mapsto ab,\ b\mapsto c,\ c\mapsto a$, a substitution
related to Narayana's cow sequence \seqnum{A000930};
see~\cite{shallit2026narayana}. Its square is
\[
\tau:\quad a\mapsto abc,\qquad b\mapsto a,\qquad c\mapsto ab.
\]
Each substitution word begins with its only $a$. Thus the
$n$th occurrence of $a$ starts the block $\tau(w_n)$, and
the next gap is $|\tau(w_n)|$.

Since the position of the $n$th $a$ is at least $n$, the
tests at $n$ and $n-1$ can use $A_n$. If $w_n=a$, then
$n\in A_n$ and the gap is $3$. Every $b$ follows an $a$,
so $w_n=b$ gives $n\notin A_n$, $n-1\in A_n$, and gap $1$.
Every $c$ follows a $b$, so $w_n=c$ gives $n,n-1\notin A_n$
and gap $2$. This recovers the hiccup rule.
\medbreak
A final example comes from the Thue--Morse word.
The \emph{evil numbers}~\cite[p. 431]{berlekamp1982} are the
nonnegative integers with an even number of $1$'s in binary.
They are the positions of $0$ in the Thue--Morse word, counted
from $0$, and form sequence \seqnum{A001969}.

Write $d_i$ for the Thue--Morse digit at position $i$. Since
$(d_{2i},d_{2i+1})=(d_i,1-d_i)$, the unique zero in this pair
occurs at position $2i+d_i$. Thus, with $a_1=0$, we have
$a_n=2(n-1)+d_{n-1}$ and $h_n=2+d_n-d_{n-1}$. For $n\geq2$
we have $n<a_n$, so the membership tests at $n$ and $n-1$
can use the generated prefix $A_n$. The gaps are therefore
given by
\[
h_n=
\begin{cases}
1, & n\in A_n \text{ and } n-1\notin A_n,\\
3, & n\notin A_n \text{ and } n-1\in A_n,\\
2, & \text{otherwise}.
\end{cases}
\]
At $n=1$, the same rule gives the correct gap $3$, since
$A_1=\{0\}$. Thus the evil numbers form a hiccup sequence.

\medbreak
The paper is organized as follows.
In Section~2 we describe hiccup rules by binary decision
trees. In Section~3 we construct substitutions for six
hiccup sequences with gaps $1$, $2$, and $3$. 
Their decision trees are similar, but their combinatorial
properties are very different. 
Section~4 gives a sufficient condition for
the indicator word of a hiccup sequence to be morphic.
In Section~5 we go in the other direction and construct
hiccup rules for the even Dumont--Thomas numbers of 
an Arnoux--Rauzy family that includes the Tribonacci
substitution. Sections 4 and 5 can be read independently of the six examples, so readers interested in the general results can go directly to Section 4 after the definitions.

\section{Hiccup sequences and binary trees}

A \emph{hiccup sequence} $(a_n)$ is defined recursively by
\[
a_{n+1}=a_n+h_n,
\]
where the increment $h_n$ takes values in a finite set $H$ of positive integers, starting from an initial
number $a_1$. The value of $h_n$ is determined by the membership pattern of the integers
\[
n-j,\qquad j\in J,
\]
in the previously generated set
\[
A_n=\{a_1,\dots,a_{n}\},
\]
where $J$ is a finite set of \emph{integers}.

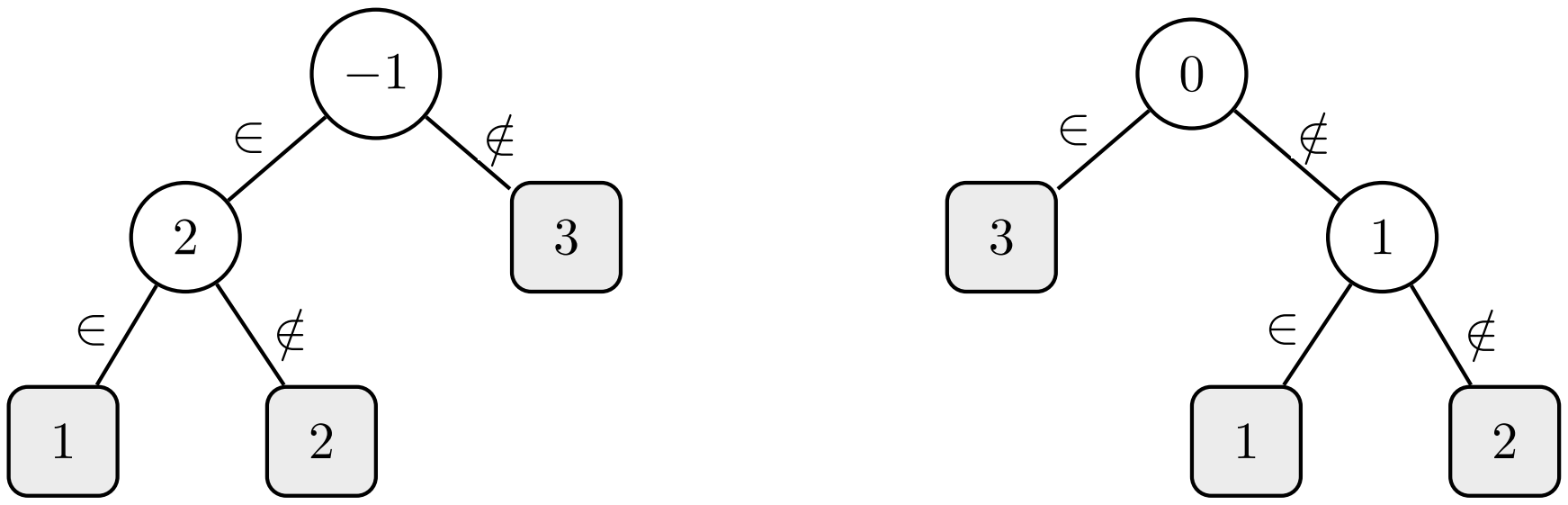
\begin{figure}[ht]
\centering

\begin{tikzpicture}[
    internal/.style={circle, draw, thick, minimum size=8mm},
    leaf/.style={rectangle, draw, thick, rounded corners, minimum size=8mm, fill=gray!15},
    edge/.style={thick},
    every node/.style={font=\small}
]

\node[internal] (A0) at (0,2) {$-1$};
\node[internal] (A1) at (-1.4,0.8) {$2$};
\node[leaf]     (A2) at (-2.3,-0.7) {$1$};
\node[leaf]     (A3) at (-0.4,-0.7) {$2$};
\node[leaf]     (A4) at (1.4,0.8) {$3$};

\draw[edge] (A0) -- (A1)
    node[pos=.25, left=6pt, fill=white, inner sep=1pt] {$\in$};

\draw[edge] (A0) -- (A4)
    node[pos=.25, right=6pt, fill=white, inner sep=1pt] {$\notin$};

\draw[edge] (A1) -- (A2)
    node[pos=.45, left=3pt, fill=white, inner sep=1pt] {$\in$};

\draw[edge] (A1) -- (A3)
    node[pos=.45, right=4pt, fill=white, inner sep=1pt] {$\notin$};

\begin{scope}[xshift=6cm]

\node[internal] (B0) at (0,2) {$0$};
\node[leaf]     (B1) at (-1.4,0.8) {$3$};
\node[internal] (B2) at (1.4,0.8) {$1$};
\node[leaf]     (B3) at (0.4,-0.7) {$1$};
\node[leaf]     (B4) at (2.3,-0.7) {$2$};

\draw[edge] (B0) -- (B1)
    node[pos=.25, left=6pt, fill=white, inner sep=1pt] {$\in$};

\draw[edge] (B0) -- (B2)
    node[pos=.25, right=6pt, fill=white, inner sep=1pt] {$\notin$};

\draw[edge] (B2) -- (B3)
    node[pos=.45, left=3pt, fill=white, inner sep=1pt] {$\in$};

\draw[edge] (B2) -- (B4)
    node[pos=.45, right=4pt, fill=white, inner sep=1pt] {$\notin$};

\end{scope}

\end{tikzpicture}

\caption{The decision trees $(((1),2,(2)),-1,(3))$ and
$((3),0,((1),1,(2)))$ corresponding to the hiccup sequences
(\ref{hic1}) and (\ref{hic2}) in the introduction.}
\label{fig:trees}
\end{figure}

This membership pattern can be described by a binary decision tree.
For instance, the two hiccup sequences in (\ref{hic1}) and (\ref{hic2}) that we met in the introduction
are defined by the 
trees in Fig.~\ref{fig:trees}, in which the labels of the internal nodes mark the $j\in J$
and the labels of the leaves mark the $h\in H$.

An $(a,T)$-hiccup sequence is defined by an initial number $a_1=a$ and a
binary decision tree $T$.
Our standing assumption is that the left child marks the membership (shown by $\in$),
and the right marks the non-membership ($\notin$). 
\begin{definition}\label{DEF:hiccup}
Binary trees with label set $L$ are defined recursively as follows.
\begin{enumerate}
    \item  For every symbol \(x\in L\), the one-node tree \((x)\) is a binary tree.

    \item If \(T_1\) and \(T_2\) are binary trees and \(x\in L\) is an
    internal-node label, then
    \[
    (T_1,x,T_2)
    \]
    is a binary tree with root \(x\), left subtree \(T_1\), and right
    subtree \(T_2\).
\end{enumerate}
In our case, the label set is equal to $J\subset \mathbb Z$, and the labels for the leaves are
in $H$, which contains positive numbers only. Different nodes may have the same label. For example,
\[
(((1),2,(2)),-1,(3))
\]
denotes the binary tree whose root is \(-1\), whose left subtree has
root \(2\) and leaves \(1,2\), and whose right subtree is leaf \(3\).
This is the tree for hiccup (\ref{hic1}). The binary tree
for the other hiccup sequence is $((3),0,((1),1,(2)))$.
\end{definition}

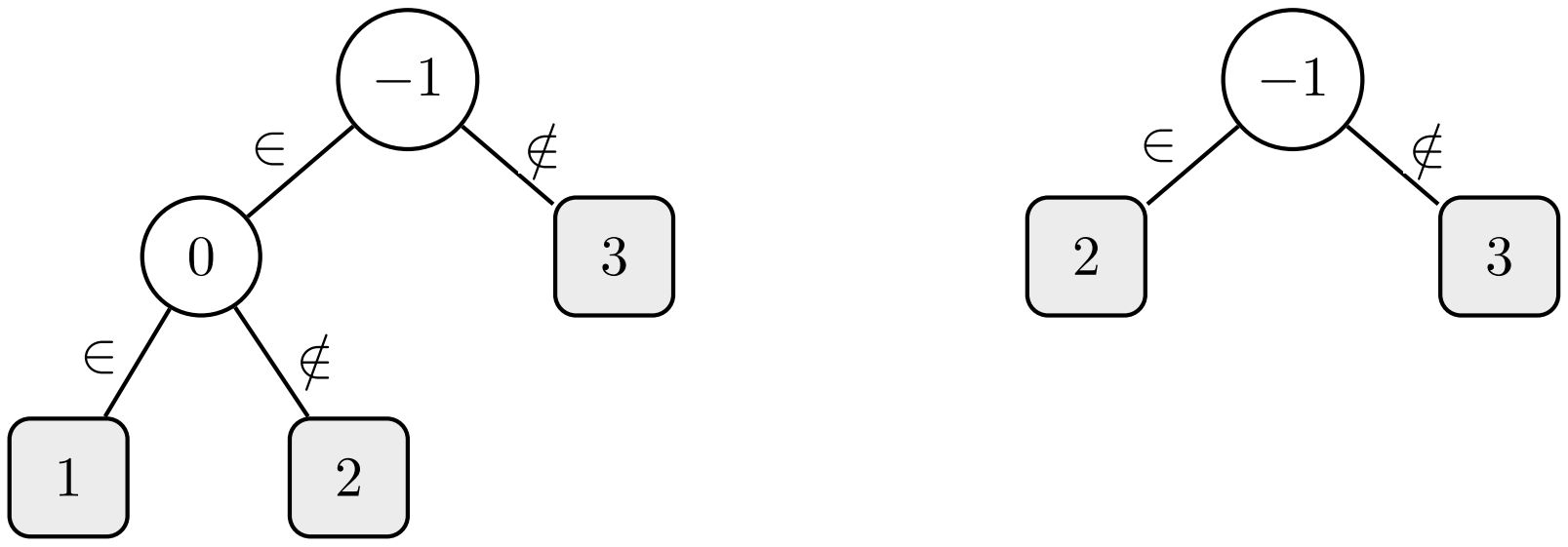
\begin{figure}[hb]
\begin{center}
\begin{tikzpicture}[
    internal/.style={circle, draw, thick, minimum size=8mm},
    leaf/.style={rectangle, draw, thick, rounded corners, minimum size=8mm, fill=gray!15},
    edge/.style={thick},
    every node/.style={font=\small}
]

\node[internal] (A0) at (0,2) {$-1$};
\node[internal] (A1) at (-1.4,0.8) {$0$};
\node[leaf]     (A2) at (-2.3,-0.7) {$1$};
\node[leaf]     (A3) at (-0.4,-0.7) {$2$};
\node[leaf]     (A4) at (1.4,0.8) {$3$};

\draw[edge] (A0) -- (A1)
    node[pos=.25, left=6pt, fill=white, inner sep=1pt] {$\in$};

\draw[edge] (A0) -- (A4)
    node[pos=.25, right=6pt, fill=white, inner sep=1pt] {$\notin$};

\draw[edge] (A1) -- (A2)
    node[pos=.45, left=3pt, fill=white, inner sep=1pt] {$\in$};

\draw[edge] (A1) -- (A3)
    node[pos=.45, right=4pt, fill=white, inner sep=1pt] {$\notin$};

\begin{scope}[xshift=6cm]

\node[internal] (A0) at (0,2) {$-1$};
\node[leaf] (A1) at (-1.4,0.8) {$2$};
\node[leaf]     (A4) at (1.4,0.8) {$3$};

\draw[edge] (A0) -- (A1)
    node[pos=.25, left=6pt, fill=white, inner sep=1pt] {$\in$};

\draw[edge] (A0) -- (A4)
    node[pos=.25, right=6pt, fill=white, inner sep=1pt] {$\notin$};


\end{scope}

\end{tikzpicture}
\caption{Two decision trees that produce the same hiccup sequence.}
\label{fig:2trees}
\end{center}
\end{figure}

It may happen that a binary tree has a redundant leaf, which is never chosen. For instance, in Fig.~\ref{fig:2trees},
the tree on the left has redundant leaf $1$, and gives the same sequence as the tree on the
right. With $a=1$ it produces \seqnum{A007066} that we studied in~\cite{fokkink2026}.

The complement of a hiccup sequence need not be hiccup. As an example, consider
the hiccup sequence for $a=2$ and $T=((1),0,(2))$:
\[
2,4,5,7,8,9,11,12,13,14,16,17,18,19,20,22,23,24,25,\ldots
\]
It turns out to be the complement of the set of triangular numbers \seqnum{A000217}.
They have unbounded gaps, so they do not form a hiccup sequence.
It can happen, however, that the complement is a hiccup sequence.
The $(a,T)$-hiccup sequence for $a=1$ and $T=((2),0,(1))$ 
gives the lower Wythoff numbers \seqnum{A000201}.
Their complement, the upper Wythoff numbers \seqnum{A001950}
form the hiccup sequence for $a=2$ and $T=((2),0,(3))$,
see \cite{fokkink2026}.

\begin{proposition}\label{pro:plus1}
    A sequence $S$ is hiccup if and only if $S+1$ is hiccup.
\end{proposition}
\begin{proof}
    For a binary tree $T$ let $T'=T-1$ be the tree in which $1$ is subtracted from the labels of the internal
    nodes of $T$. Let $S$ be the $(a,T)$-hiccup sequence. We claim that the $(a',T')$-hiccup sequence $S'$ 
    is equal to $S+1$
    if $a'=a+1$.
    
    We need to prove that $a'_n=a_n+1$. This is true for $n=1$ since $a'=a+1$. By induction, suppose that
    $a'_j=a_j+1$ for $j\leq n$. In particular, the set of initial entries satisfies $A'_n=A_n+1.$ The
    label set $J'$ for $T'$ is equal to $J-1$. Therefore, the membership pattern 
    \[n-j'=n-(j-1)=(n-j)+1\in A_n'\]
    corresponds to
    \[(n-j)\in A_n\]
    and ends in the same leaf. It follows that \[a'_{n+1}-a'_n=a_{n+1}-a_n\]
    and $S'$ is a translation of $S$.
\end{proof}

This shows that we may limit our attention to hiccup sequences with non-negative terms.

\begin{remark}
Additions preserve hiccup sequences, but multiplications need
not.
For a counterexample, let $S$ be the set of positive even
Zeckendorf numbers and let $t_n$ be its indicator. The terms $a_n$ of $S$ satisfy
$a_n=\lfloor(n+1)/\alpha\rfloor-1$, where
$\alpha=(\sqrt5-1)/2$; see \seqnum{A022342}.
Since $a_k\leq n$ if and only if $k+1<(n+2)\alpha$,
the number of elements of $S$ that are less than or equal to $n$
is $\lfloor(n+2)\alpha\rfloor-1$.
Taking the difference of the counts at $n$ and $n-1$ gives
\[
t_n=\lfloor(n+2)\alpha\rfloor-\lfloor(n+1)\alpha\rfloor
\qquad(n\geq1).
\]
Since $1/\alpha=1+\alpha$, the formula for $a_n$ gives
\[
a_{n+1}-a_n
=1+\lfloor(n+2)\alpha\rfloor-\lfloor(n+1)\alpha\rfloor
=1+t_n.
\]
Thus the gap after $a_n$ is $2$ if $n\in S$ and $1$ otherwise.

If $2S$ were a hiccup sequence, then at step $n$ its rule would
have to determine whether $2n\in 2S$ using only membership tests
at finitely many fixed offsets from $n$. We show that this is
impossible.

Suppose that a finite decision tree generates $2S$ from
some finite initial segment.
At step $n=2k$, the generated prefix is
$\{2a_1,\ldots,2a_{2k}\}$. Tests at odd integers always give
a negative answer. A test at an even integer $2k+2c$
reduces, on dividing by $2$, to testing whether $k+c$
belongs to $\{a_1,\ldots,a_{2k}\}$. Since $a_{2k}\geq 2k$,
we have $1\leq k+c\leq a_{2k}$ for each fixed $c$ and all
sufficiently large $k$. The answer is therefore $t_{k+c}$.
The tree must determine the gap $2(1+t_{2k})$, and hence
the bit $t_{2k}$, from finitely many bits $t_{k+c}$. These
bits lie in a window of fixed size around $k$, increasingly
far from the deciding bit at $2k$.

Write $k\alpha=q+x$, where $q=\lfloor k\alpha\rfloor$ and
$x=\{k\alpha\}$. The integer part $q$ cancels in the formula
for each tested bit, giving
\[
t_{k+c}
=\lfloor x+(c+2)\alpha\rfloor-\lfloor x+(c+1)\alpha\rfloor.
\]
For $t_{2k}$, we get $2k\alpha=2q+2x$. The integer part
$2q$ cancels, giving
\[
t_{2k}=\lfloor 2x+2\alpha\rfloor-\lfloor 2x+\alpha\rfloor.
\]
The finitely many tested bits divide the circle into
intervals on each of which all the answers are constant.
The bit $t_{2k}$ is $1$ on two arcs of length $\alpha/2$.
If an endpoint of one of these arcs lies inside an interval
of the partition, then points just to either side of that
endpoint give the same answers to all the tests but require
different gaps. By density of $\{k\alpha\}$, we can find
such points on both sides with $k$ arbitrarily large.

To see that there is such an endpoint, put
$x_0=(1-\alpha)/2$. At $x_0$, the second argument in the
formula for $t_{2k}$ is $1$ and the first is $1+\alpha$.
As $x$ passes through $x_0$, the second floor increases
by $1$ and the first stays constant. Thus $t_{2k}$ is
$1$ just to the left of $x_0$ and $0$ just to the right.

The endpoints of the partition given by the tests occur
where $x+(c+2)\alpha$ or $x+(c+1)\alpha$ is an integer.
Each therefore has the form $m\alpha+\ell$ for integers
$m$ and $\ell$. If $x_0=m\alpha+\ell$, then
$(2m+1)\alpha=1-2\ell$, contradicting the irrationality
of $\alpha$. Hence $x_0$ lies inside one of the intervals
of the partition. This gives the contradiction, so $2S$
admits no hiccup rule.
\end{remark}

\section{Six 1,2,3 hiccup sequences}

We consider sequences with the same hiccup set $H=\{1,2,3\}$
and the same binary tree shape, as shown in Table~\ref{tbl:1}.
We represent each sequence by its indicator word:
the $n$th letter is $1$ if and only if $n$ belongs to the sequence.
We prove that these words are morphic using the substitutions
in Table~\ref{tbl:2}.

For each tree, we choose the smallest positive initial value $a$
for which the indicator word is not eventually periodic.
We define the \emph{slope} of $(a_n)$, whenever the limit exists, by
\[
\lambda=\lim_{n\to\infty}\frac{a_n}{n}.
\]
The slope represents the asymptotic average gap between consecutive terms.

\begin{table}[ht]
\centering
\begin{tabular}{clcccc c}
\hline
$a$ & $T$ & slope & minimal polynomial & deg. & Pisot? & OEIS\\
\hline
1 & $(((1),2,(2)),-1,(3))$ & 2.2469796 & $X^3-2X^2-X+1$ & 3 & yes & \seqnum{A403086}\\
1 & $(((2),2,(1)),-1,(3))$ & 2.4486781 & $X^4-3X^3+2X^2-2X+1$ & 4 & yes & \seqnum{A403087}\\
1 & $(((1),1,(3)),-1,(2))$ & 2.0000000 & $X-2$ & 1 & --- & \seqnum{A403088}\\
1 & $(((3),1,(1)),-1,(2))$ & 2.0402870 & $X^5-X^4-2X^3-X+1$ & 5 & no & \seqnum{A403089}\\
2 & $(((2),0,(3)),-1,(1))$ & 1.8392868 & $X^3-X^2-X-1$ & 3 & yes & \seqnum{A403090}\\
2 & $(((3),0,(2)),-1,(1))$ & 1.8019377 & $X^3-X^2-2X+1$ & 3 & no & \seqnum{A403091}\\
\hline
\end{tabular}
\caption{Six $(a,T)$-hiccup sequences for $H=\{1,2,3\}$. We construct a substitution for each sequence, as shown in Table~2. The third column gives the slope, an algebraic number, and the fourth its minimal polynomial over $\mathbb{Q}$. The slopes and their minimal polynomials were initially conjectured from numerical data. The last column gives the OEIS entry of each sequence.}\label{tbl:1}
\end{table}

The reciprocal of the slope is the density $\delta$ of the sequence.
If the membership tests were independent, we could compute the
average gap between consecutive terms from the decision tree.
For instance, for hiccup sequence 1, assuming independent membership
with probability $\delta$, we would obtain
\[
\delta^2\cdot 1+\delta(1-\delta)\cdot 2+(1-\delta)\cdot 3=\lambda.
\]
Substituting $\delta=1/\lambda$, we find that $\lambda$ must be a root of
\[
x^3-3x^2+x+1=0,
\]
whose positive root greater than $1$ is $1+\sqrt{2}$.

The actual slope of hiccup sequence 1 is smaller.
For hiccup sequence 3, the same computation gives
\[
\delta^2\cdot 1+\delta(1-\delta)\cdot 3+(1-\delta)\cdot 2=\lambda
\]
and the polynomial
\[
x^3-2x^2-x+2=0.
\]
Its roots are $-1,1,2$, and in this case the root greater than $1$
agrees with the actual slope.

\begin{table}[ht]
\centering
\small
\begin{tabular}{c|c|p{10cm}}
\hline
\textbf{$a$} & \textbf{$T$} & \textbf{Substitution} \\
\hline
1
&
$(((1),2,(2)),-1,(3))$
&
$a\mapsto b,\ b\mapsto ca,\ c\mapsto cca,\ x\mapsto xy,\ y\mapsto ca$
\\[0.4em]
1
&
$(((2),2,(1)),-1,(3))$
&
$a\mapsto eb,\ b\mapsto c,\ c\mapsto d,\ d\mapsto ea,\ e\mapsto eea,\ x\mapsto xy,\ y\mapsto ea$
\\[0.4em]
1
&
$(((1),1,(3)),-1,(2))$
&
$a\mapsto b,\ b\mapsto ccb,\ c\mapsto ca,\ x\mapsto xy,\ y\mapsto a$
\\[0.4em]
1
&
$(((3),1,(1)),-1,(2))$
&
$a\mapsto eeb,\ b\mapsto c,\ c\mapsto d,\ d\mapsto a,\ e\mapsto ea,\ x\mapsto xy,\ y\mapsto a$
\\[0.4em]
2
&
$(((2),0,(3)),-1,(1))$
&
$a\mapsto cb,\ b\mapsto ccb,\ c\mapsto a,\ x\mapsto xb$
\\[0.4em]
2
&
$(((3),0,(2)),-1,(1))$
&
$a\mapsto ccb,\ b\mapsto cb,\ c\mapsto a,\ x\mapsto xb$
\\
\hline
\end{tabular}
\caption{Substitutions generating the six indicator words.
In each case, we take the fixed point beginning in $x$.
In rows 1 and 3, the letters $x,a,b$ code to $1$.
In rows 2 and 4, the letters $x,a,b,c,d$ code to $1$.
In rows 5 and 6, the letters $a,b$ code to $1$.
All other letters code to $0$.}
\label{tbl:2}
\end{table}

\subsection{Hiccup sequence 1}

Our first hiccup sequence is given in Equation~\ref{hic1}.
As mentioned in the introduction, it is related to a sequence
of Kimberling and a substitution of Bombieri and Taylor.

\begin{proposition}\label{pro:1}
The hiccup sequence for $a=1$ and $T=(((1),2,(2)),-1,(3))$
consists of the positions of $1$, counted from $1$, in the
coded fixed point of the substitution
\[
\tau:\quad a\mapsto b,\quad b\mapsto ca,\quad c\mapsto cca,
\quad x\mapsto xy,\quad y\mapsto ca.
\]
The fixed point begins in $x$, and the coding is
$\phi(x)=\phi(a)=\phi(b)=1$ and $\phi(c)=\phi(y)=0$.
\end{proposition}

The restriction of $\tau$ to $\{a,b,c\}$ appears as a
motivating example in Bombieri and Taylor's 1986 paper
linking diffraction in aperiodic structures to substitution
rules, Pisot numbers, and cut-and-project sets~\cite{bombieri1986}.
The letters $x$ and $y$ are transient and each occurs once
in the fixed point:
\begin{equation}\label{eq:kim}
xycaccabccaccabcaccaccabccaccabcaccab\cdots.
\end{equation}

We call the image $\tau(w)$ of a single letter $w$ a
\emph{substitution word}, and its image under $\phi$ a
\emph{code word}. The non-transient code words are
of the form $0^k1$ for $k\in\{0,1,2\}$.

\begin{proof}
We denote the fixed point by $\omega=w_1w_2\cdots$.
We first establish four properties of $\omega$.
\begin{enumerate}
    \item Every $a$ is preceded by $c$.
    \item Every $b$ is preceded by $a$.
    \item If $w_n=b$, then $w_{n-3}$ codes to $0$ under $\phi$.
    \item If $w_n=a$, then $w_{n-3}$ codes to $1$ under $\phi$.
\end{enumerate}

The substitution words that contain $a$ are $ca$ and $cca$.
This establishes claim 1. Every $b$ comes from an $a$.
By claim 1, that $a$ is preceded by $c$, so the $b$ is
the last letter of the image $ccab$ of $ca$. This
establishes claims 2 and 3.

The transients produce the prefix $xyca$, which agrees with
claim 4 since $x$ codes to $1$. All other occurrences of $a$
are in the substitution words $ca$ or $cca$. If the $a$
occurs in $cca$, the letter three positions before it is
the final letter of the preceding substitution word. Every
non-transient substitution word ends in $a$ or $b$, and
both letters code to $1$. If the $a$ occurs in $ca$, then
this $ca$ is the image of a $b$. By claims 1 and 2, every
$b$ is the final letter of an occurrence of $cab$.
The image of $cab$ is $ccabca$, so the letter three
positions before its final $a$ is also an $a$. This
establishes claim 4.

Let $S=\{s_1<s_2<\cdots\}$ be the positions of $1$ in
$\phi(\omega)$. Since each code word contains exactly one
$1$, the $n$th $1$ occurs in the code word of $w_n$.

The fixed point begins with $xyca$, so $s_1=1$ and $s_2=4$.
At the first step, $2$ is absent from the generated prefix
$\{1\}$, so the rule gives the correct gap $3$. For $n\geq2$,
the code word of $w_n$ ends in $1$. Hence $s_n$ is the last
position of that code word, and $s_{n+1}-s_n$ is the length
of the next code word, that of $w_{n+1}$.

Since $s_2=4$ and the gaps are positive integers,
$s_n\geq n+2$ for $n\geq2$. Thus membership of $n+1$ and
$n-2$ in $S$ agrees with membership in the generated prefix
$\{s_1,\ldots,s_n\}$.

If $n+1\notin S$, then $w_{n+1}=c$. Its code word is $001$,
so the gap is $3$. If $n+1\in S$, then $w_{n+1}$ is $a$ or
$b$, with code words $1$ and $01$, respectively. If
$w_{n+1}=b$, then $n-2\notin S$ by claim 3 and the gap is
$2$. If $w_{n+1}=a$, then $n-2\in S$ by claim 4 and the
gap is $1$. This recovers the hiccup rule for $S$.
\end{proof}

Starting from $00$, Kimberling repeatedly applies
the rewriting rules $00\mapsto001$ and $1\mapsto011$.
The resulting words converge to the infinite word
\begin{equation}\label{kim1}
\kappa=001011001101100101101100110110010110\cdots.
\end{equation}
The positions of the zeros in $\kappa$, counted from $1$,
form \seqnum{A286060}.

\begin{proposition}\label{pro:2}
The hiccup sequence with $a=1$ and $T=(((1),2,(2)),-1,(3))$
is obtained from \seqnum{A286060} by deleting its second
entry, $2$.
\end{proposition}
\begin{proof}
We claim that $\kappa$ has the following properties:
\begin{enumerate}
    \item[$i$.] No letter occurs three times in a row.
    \item[$ii$.] Every $00$ is preceded by $11$, except at the start of the word.
    \item[$iii$.] Every $101$ is a suffix of $0y101$ for $y\in\{0,1\}$.
\end{enumerate}
Starting from $00$, each word can be read from left to right
as a concatenation of $00$, $01$, and $1$. An unpaired $0$
is left unchanged, so the pair $01$ is rewritten as $0011$.
The output blocks $001$, $0011$, and $011$ have no runs of
length three, even across block boundaries, since each block
starts with $0$ and ends with $1$. This proves property~$i$.

The limiting word $\kappa$ is fixed by the rewriting rule,
since any finite prefix of the output is determined by a
finite prefix of the input. We can therefore use the same
block decomposition in $\kappa$. For property~$ii$, it
remains to show that $0100$ does not occur in $\kappa$.
By the block structure, it would have to occur across the
boundary in either $001\,001$ or $001\,0011$. These pairs
of blocks arise from rewriting $0000$ and $0001$,
respectively. Neither word can occur, by property~$i$.
This proves property~$ii$.

Property~$iii$ follows from the block structure.
Every occurrence of $101$ crosses a boundary of the form
$001\,011$, $011\,011$, or $0011\,011$.
In the first case, it is the suffix of $00101$.
In the other two cases, it is the suffix of $01101$.

Write $\kappa=v_1v_2\cdots$. Apart from the first letter,
code $\kappa$ as follows:
\begin{enumerate}
    \item If $0$ is preceded by $1$, code it as $a$.
    \item If $0$ is preceded by $0$, code it as $b$.
    \item Code $1$ as $c$.
\end{enumerate}
It immediately follows that $a$ is preceded by $c$.
Property~$i$ implies that $b$ is preceded by $a$, except
at the start of the word. Thus, away from the initial letters,
the coded sequence satisfies properties 1 and 2 in the proof
of Proposition~\ref{pro:1}.

To verify property 3, if $v_n$ codes as $b$, then it is the
final $0$ in $01100$, so $v_{n-3}=1$. Remembering that we
trace zeros in Kimberling's $\kappa$, this confirms
property 3 in the proof of Proposition~\ref{pro:1}.
If $v_n$ codes as $a$, then the next letter $v_{n+1}$ can
be $0$ or $1$. In the first case, $v_n$ is the fourth letter
in $01100$, so $v_{n-3}$ is its first zero. If the next
letter is $1$, then $v_n$ is the middle letter of $101$,
which is a suffix of $0y101$. Here $v_{n-3}$ is the first
letter of $0y101$, again a zero. This confirms property~4.

To justify the identification, split the output of $00$ as
$0\mid01$, leave an unpaired $0$ unchanged, and retain
$1\mapsto011$. Each input letter then produces one block
beginning with its only zero. Apart from the initial letter,
the blocks corresponding to the coded letters $a,b,c$
have lengths $1,2,3$, respectively.
Thus, if $b_i$ is the position of the $i$th zero in $\kappa$,
the gap $b_{i+1}-b_i$ is the block length corresponding
to $v_i$.

Remove $b_2=2$, setting $a_1=1$ and $a_n=b_{n+1}$ for
$n\geq2$. The gap $a_{n+1}-a_n=b_{n+2}-b_{n+1}$ is then
the block length corresponding to $v_{n+1}$. The properties
established above give, for $n\geq5$, a gap of $3$ if $n+1$
is absent, $2$ if $n+1$ is present but $n-2$ is absent,
and $1$ otherwise. Since $n-2\geq3$, removing $2$ affects
neither test. Moreover, $a_2=4$ and the gaps are positive
integers, so $a_n\geq n+2$ for $n\geq2$. Both tests can
therefore be made in the generated prefix
$\{a_1,\ldots,a_n\}$. The first four gaps, from
$1,4,7,8,11$, satisfy the same rule. This proves the
identification.
\end{proof}

Kimberling conjectured a slope of
\[
\lambda=\lim_{n\to\infty}\frac{a_n}{n}
      =2.24\ldots
\]
for \seqnum{A286060},
and that
\[
-1<
\frac {a_{n}}{n+1}-\lambda
<2
\]
for all \(n> 1\). Note that we used index $n+1$ instead of Kimberling's $n$, since
our hiccup sequence skips his second value of $2$. 
The first claim follows from the substitution that generates the sequence.
The upper bound in the second claim can be reduced to $0$. 

We call the substitution
\[
a\mapsto b,\qquad b\mapsto ca,\qquad c\mapsto cca
\]
the BT substitution, after Bombieri and Taylor. Its incidence matrix records the number of occurrences of each letter in the substitution words:
\[
M_{\mathrm{BT}}=
\begin{pmatrix}
0&1&1\\
1&0&0\\
0&1&2
\end{pmatrix}.
\]
Rows and columns are indexed by \(a,b,c\).
$M_{\mathrm{BT}}$ has largest eigenvalue 
\[
\lambda=1+2\cos\left(\frac{2\pi}7\right)
\]
and eigenvector
\[
\begin{pmatrix}
    \frac{1}{\lambda+1} \\
    \frac{1}{\lambda^2+\lambda} \\
    \frac{\lambda-1}{\lambda}
\end{pmatrix}.
\]
The algebraic conjugates of $\lambda$ are
$1+2\cos(4\pi/7)$ and $1+2\cos(6\pi/7)$,
both of absolute value less than $1$,
so $\lambda$ is a Pisot number.

\begin{corollary}\label{cor:kim1}
    Kimberling's first claim for \emph{\seqnum{A286060}} holds:
    \[
    \lim_{n\to\infty}\frac{a_n}{n}=1+2\cos\left(\frac{2\pi}{7}\right).
    \]
\end{corollary}
\begin{proof}
Transient letters do not contribute to the limit. The slope is the
reciprocal of the frequency of $a$ and $b$ in the fixed point of the
BT substitution.
This frequency of ones is
\[
\tfrac{1}{\lambda+1} + \tfrac{1}{\lambda^2+\lambda}=\tfrac{1}{\lambda}
\]
with reciprocal $\lambda$. This settles the first statement of Kimberling's conjecture.
\end{proof}

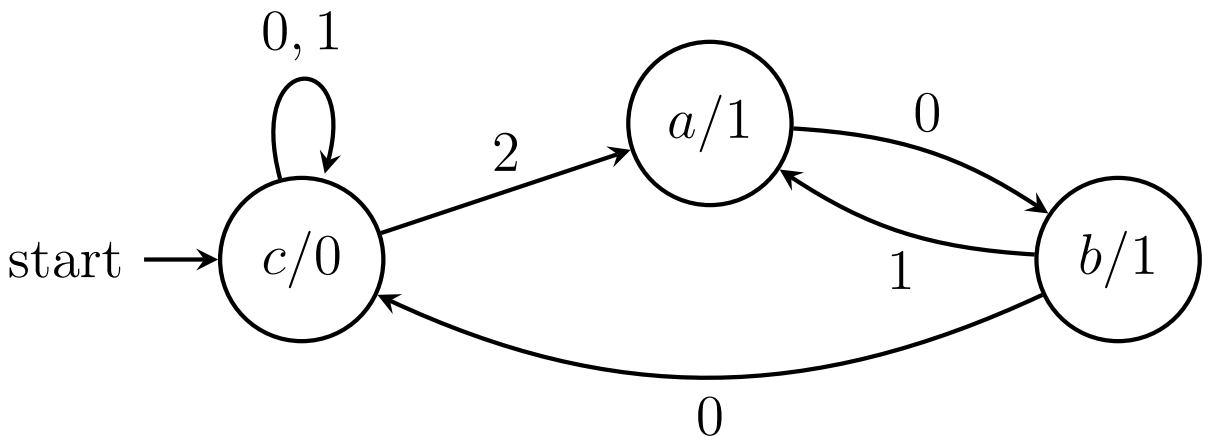
\begin{figure}
\centering
\begin{tikzpicture}[
    scale=0.9,
    transform shape,
    ->, >=stealth, thick,
    every state/.style={draw, circle, minimum size=12mm}
]
\node[state, initial] (0) at (0,0) {$c/0$};
\node[state] (1) at (3,1) {$a/1$};
\node[state] (2) at (6,0) {$b/1$};

\path
(0) edge[loop above] node {$0,1$} (0)
    edge node[above] {$2$} (1)
(1) edge[bend left=15] node[above] {$0$} (2)
(2) edge[bend left=15] node[below] {$1$} (1)
    edge[bend left=25] node[below] {$0$} (0);
\end{tikzpicture}
\caption{The automaton for the Bombieri-Taylor substitution with the coding
$a,b\mapsto 1$ and $c\mapsto 0$ as in our hiccup sequence. Away from the initial letters, Kimberling's
$\kappa$ has the complementary coding $0\leftrightarrow1$.}\label{fig:beetee_rep}
\end{figure}

The \emph{prefix automaton} of the BT substitution is shown in Fig.~\ref{fig:beetee_rep}.
Its states are the letters $a,b,c$. Each letter in a substitution word
gives a transition, labelled by its position starting from $0$.
For example, $\sigma(c)=cca$ gives two transitions from $c$ to $c$,
labelled $0$ and $1$, and one from $c$ to $a$, labelled $2$.

The \emph{Dumont--Thomas numeration system} is obtained by listing
the admissible paths of the prefix automaton in \emph{radix order}:
first by length, then lexicographically.
Paths beginning with $0$ are excluded, except for the path $0$ itself.
For the BT substitution, the first eleven paths in radix order are
\[
\begin{array}{c|ccccccccccc}
n       & 0&1&2&3&4&5&6&7&8&9&10\\ \hline
\operatorname{path}
        &0&1&2&10&11&12&20&100&101&102&110
\end{array}
\]
The $n$-th path, which we denote by $(n)_{\mathrm{BT}}$, represents the integer $n$.
For instance, $(9)_{\mathrm{BT}}=102$.

A Dumont--Thomas representation locates a letter in the fixed point by counting the letters we skip. For the BT substitution $\sigma(a)=b$, $\sigma(b)=ca$, $\sigma(c)=cca$, the fixed point begins
\[
\omega=\sigma^\infty(c)=ccaccabccaccabc\boldsymbol{a}ccaccab\cdots.
\]
Consider $201$. Starting from $c$, the digit $2$ selects $a$ in $\sigma(c)=cca$, skipping two copies of $c$, each contributing $|\sigma^2(c)|=7$ letters. The digit $0$ selects $b$ in $\sigma(a)=b$, skipping nothing, and the digit $1$ selects $a$ in $\sigma(b)=ca$, skipping one letter. We highlighted this letter in the fixed point. Thus
\[
(15)_{\mathrm{BT}}=201,\qquad 15=2\cdot7+0\cdot3+1.
\]

The even Zeckendorf numbers in~\ref{eq:zeckendorf-hiccup}
are the positive integers whose Zeckendorf
representations end in $0$.
If we subtract 1 from our hiccup sequence in Equation~\ref{hic1}, then we get the sequence of numbers
with BT representation ending in $0$:
\begin{proposition}\label{pro:shiftan}
    Let $(a_n)$ be our hiccup sequence with $a_1=1$ and $T=(((1),2,(2)),-1,(3))$. 
    Then
    \[
    (a_{n+1}-1)_{\mathrm{BT}}=(n)_{\mathrm{BT}}0,\qquad n\geq 1.
    \]
In other words, subtracting $1$ from the terms $a_2,a_3,\ldots$
gives precisely the positive integers whose Dumont--Thomas
representations end in $0$.
\end{proposition}
\begin{proof}
    The numbers with a BT representation that ends in $0$ correspond to the initial letters
    of each substitution word of the fixed point
    \[
    \omega_c=\sigma^\infty(c)=(cca)(cca)(b)(cca)(cca)(b)(ca)(cca)(cca)(b)\cdots.
    \]
    The fixed point in Equation~\ref{eq:kim}
    corresponds to the final letters of each substitution word, except
    for the transient word $xy$ at the beginning
    \[
    \omega_x=
    \sigma^\infty(x)=(xy)(ca)(cca)(b)(cca)(cca)(b)(ca)(cca)(cca)(b)\cdots
    \]
 The initial segment $xyca$ of $\omega_x$ is one letter longer
than the initial block $cca$ of $\omega_c$.
Since the subsequent substitution blocks agree, the final positions
of these blocks in $\omega_x$ coincide with the initial positions
of the following blocks in $\omega_c$.
The hiccup sequence is indexed from $1$, whereas positions in
$\omega_c$ are indexed from $0$, which accounts for subtracting $1$
from $a_{n+1}$.
\end{proof}

A numeration system is called \emph{positional} if there exists a sequence
of place values $U_0,U_1,\ldots$ such that every representation
$(n)_{\mathrm{BT}}=d_k\cdots d_0$ satisfies
\[
n=\sum_{i=0}^k d_i U_i.
\]
For the BT substitution, these place values are the lengths of the
iterated images of $c$:
\[
U_n=|\sigma^n(c)|=1,3,7,16,36,\ldots.
\]
The characteristic polynomial $x^3-2x^2-x+1$ of the incidence matrix
gives the recurrence
\[
U_n=2U_{n-1}+U_{n-2}-U_{n-3},\qquad n\geq3.
\]
For example, $(9)_{\mathrm{BT}}=102$, and indeed
$9=1\cdot7+0\cdot3+2\cdot1$.

Kreczman, Labbé and Stipulanti~\cite{kreczman2025}
proved that Dumont--Thomas numeration is positional if and only if
all letters occurring in non-final positions of substitution words
have the same lengths under every iterate of the substitution.
Indeed, the value of a representation is obtained by adding the lengths
of the iterated images of the skipped letters.
For the BT substitution, $c$ is the only letter that can be skipped,
so the condition is automatically satisfied.

We derive a Binet-type formula for the place values.
\begin{proposition}\label{pro:binet}
Let $\lambda_i$ for $i\in\{1,2,3\}$ be the roots of the
characteristic polynomial $p(x)=x^3-2x^2-x+1$. Then 
\[
U_n=c_1\lambda_1^n+c_2\lambda_2^n+c_3\lambda_3^n
\]
for
\[
c_j=\frac{\lambda_j(\lambda_j+1)}{p'(\lambda_j)}, \qquad j=1,2,3.
\]
\end{proposition}

Let $\lambda=\lambda_1$ be the dominant root of
$p(x)=x^3-2x^2-x+1$. Its three roots are
\[
\lambda_1=1+2\cos\frac{2\pi}{7}\approx2.247,\qquad
\lambda_2=1+2\cos\frac{4\pi}{7}\approx0.555,\qquad
\lambda_3=1+2\cos\frac{6\pi}{7}\approx-0.802.
\]
In particular, $0<\lambda_2<1$ and $-1<\lambda_3<0$.

\begin{proof}
Recall that $U_0=1$, $U_1=3$, $U_2=7$, and
$
U_{n+3}=2U_{n+2}+U_{n+1}-U_n.
$
Hence the generating function $F(z)=\sum_{n\geq0}U_nz^n$ satisfies
\[
F(z)=\frac{1+z}{1-2z-z^2+z^3}
=\frac{1+z}{\prod_{j=1}^3(1-\lambda_jz)}.
\]
Since the roots of $p$ are distinct, we can write
\[
F(z)=\sum_{j=1}^3\frac{c_j}{1-\lambda_jz},
\]
where
\[
c_j
=\frac{1+\lambda_j^{-1}}
{\displaystyle\prod_{i\ne j}(1-\lambda_i/\lambda_j)}
=\frac{\lambda_j(\lambda_j+1)}{p'(\lambda_j)}.
\]
Expanding each fraction as a geometric series and comparing
coefficients of $z^n$ gives
\[
U_n=\sum_{j=1}^3c_j\lambda_j^n,
\]
as claimed.
\end{proof}

We define the \emph{BT shift} $s(n)$ by appending a $0$ to the
Dumont--Thomas representation of $n$:
\[
(s(n))_{\mathrm{BT}}=(n)_{\mathrm{BT}}0.
\]
Thus, if $n=\sum_j d_jU_j$, then $s(n)=\sum_j d_jU_{j+1}$.

\begin{lemma}\label{lem:shiftbound}
Let $\lambda$ be the dominant root of
$p(x)=x^3-2x^2-x+1$. Then
\[
-0.218<s(n)-\lambda n<3.327,
\qquad n\geq1.
\]
\end{lemma}

\begin{proof}
Write $(n)_{\mathrm{BT}}=d_k\cdots d_0$. Then
\[
s(n)-\lambda n
=\sum_{j=0}^k d_j(U_{j+1}-\lambda U_j).
\]
By Proposition~\ref{pro:binet},
\[
U_{j+1}-\lambda U_j
=\frac{\lambda_2^{j+1}(1+\lambda_2)
-\lambda_3^{j+1}(1+\lambda_3)}
{\lambda_2-\lambda_3}.
\]
Put $w_j=U_{j+1}-\lambda U_j$. The displayed formula gives
$w_1>0$ and $w_3>0$. In the upper bound we retain the negative
$\lambda_3$ contribution at $j=1$ when bounding $d_1w_1$ by
$2w_1$. Thus
\[
s(n)-\lambda n
\leq \frac{2}{\lambda_2-\lambda_3}
\left(
\frac{\lambda_2(1+\lambda_2)}{1-\lambda_2}
-\frac{\lambda_3(1+\lambda_3)}{1-\lambda_3^2}
-(1+\lambda_3)\lambda_3^2
\right)
<3.327.
\]
For the lower bound, all even-indexed coefficients are positive,
as are $w_1$ and $w_3$. Dropping the positive contributions
and bounding the remaining odd-indexed terms gives
\[
s(n)-\lambda n
\geq-\frac{2(1+\lambda_3)}{\lambda_2-\lambda_3}
\sum_{k\geq3}\lambda_3^{2k}
=-\frac{2}{\lambda_2-\lambda_3}
\frac{\lambda_3^6}{1-\lambda_3}
>-0.218.
\]
\end{proof}

\begin{proposition}\label{pro:linearbound}
Let $(a_n)$ be our hiccup sequence with $a_1=1$ and
$T=(((1),2,(2)),-1,(3))$. Then
\[
0.782<a_{n+1}-\lambda n<4.327<2\lambda,
\qquad n\geq1.
\]
Consequently, for $n\geq 2$
\[
\frac{a_n}{n+1}-\lambda<0.
\]
\end{proposition}

\begin{proof}
By Proposition~\ref{pro:shiftan},
$a_{n+1}=s(n)+1$. The result follows immediately
from Lemma~\ref{lem:shiftbound}.
\end{proof}

\begin{corollary}\label{cor:kim2}
Kimberling's second claim for \emph{\seqnum{A286060}} holds:
\[
-1<
\frac{a_n}{n+1}-\lambda
<0
\]
for $n\geq 2$.
\end{corollary}

\begin{proof}
We only need to check the lower bound.
By the results above, for $n\geq1$,
\[
\frac{0.782-2\lambda}{n+2}
<
\frac{a_{n+1}}{n+2}-\lambda.
\]
The lower bound
is greater than $-1$ for $n\geq 2$.
The remaining case follows from
\[
\frac{a_2}{3}-\lambda
=\frac43-\lambda\approx-0.914.
\]
This establishes Kimberling's claim for $n \geq 3$ in his indexing. It fails for his first two terms.
\end{proof}

\subsection{Hiccup sequence 2}

Interchanging the outputs $1$ and $2$ in the decision tree for the
first hiccup sequence gives the second hiccup sequence, which begins
\[
1,\ 4,\ 7,\ 9,\ 12,\ 15,\ 17,\ 20,\ 21,\ 24,\
27,\ 29,\ 32,\ 35,\ 37,\ 40,\ 41,\ 44,\ 47,\ 49,\ \ldots
\]
We will use \texttt{Walnut} to verify that its indicator sequence
is obtained from the fixed point beginning with $x$ of the substitution
$\sigma$ given by
\[
a\mapsto eb,\quad b\mapsto c,\quad c\mapsto d,\quad
d\mapsto ea,\quad e\mapsto eea,\quad x\mapsto xy,\quad y\mapsto ea,
\]
under the coding $x,a,b,c,d\mapsto 1$ and $e,y\mapsto 0$.

The other fixed point beginning with $e$ is
\[
w=e\,e\,a\,e\,e\,a\,e\,b\,\cdots.
\]
Applying $\sigma$ to each letter of $w$ gives $w$ again, now
divided into blocks:
\[
w=\underbrace{eea}_{0}\mid
  \underbrace{eea}_{3}\mid
  \underbrace{eb}_{6}\mid
  \underbrace{eea}_{8}\mid\cdots.
\]
The numbers below the blocks are their starting positions,
counting from $0$. Write $s_n$ for the start of block $n$,
so that $s_0=0$. The gap $s_{n+1}-s_n$ is the length of block $n$.

In Dumont--Thomas numeration, appending a $0$ to the representation
of $n$ selects the first letter of block $n$. Thus
\[
(s_n)_{\mathrm{DT}}=(n)_{\mathrm{DT}}0,
\]
with leading zeros ignored. This is the same block-start argument
as in Proposition~\ref{pro:shiftan} for the Bombieri--Taylor system.

Since $\sigma(x)=xy$ and $\sigma(y)=ea$, the fixed point beginning
with $x$ is obtained by replacing the first $e$ of $w$ by $xy$.
The end of block $n$ is at position $s_{n+1}-1$ in $w$, counting
from $0$, and at position $s_{n+1}+1$ in the fixed point beginning
with $x$, counting from $1$.
As $n$ runs from $0$ onward, these block ends give $1$'s at
$s_1+1,s_2+1,\ldots$, and the initial $x$ gives a $1$ at $s_0+1=1$.
Thus the positions coded by $1$ are precisely $s_n+1$ for $n\geq0$.

It remains to verify that the sequence $a_{n+1}=s_n+1$ satisfies
the hiccup recurrence. For this we use \texttt{licofage}~\cite{ollinger2025}
and \texttt{Walnut}~\cite{walnut}. The numeration system is
specified by $DT_0=0$, $DT_1=1$, $DT_2=3$, $DT_3=8$, and
\[
DT_{n+4}=3DT_{n+3}-2DT_{n+2}+2DT_{n+1}-DT_n \qquad(n\geq 0).
\]
Following \cite[Section~7.7]{shallit2022}, we construct the
synchronized automaton \texttt{shift\_hs2}, which appends a zero
to $(n)_{\mathrm{DT}}$, and recognizes
the pairs $(n,s_n)$ starting from index $n=0$. The first values of $s_n$ are
$0,3,6,8,11,14,\ldots$.

Set $a_{n+1}=s_n+1$ for $n\geq 0$, so that $a_1=1$. In Walnut,
\texttt{HS2} recognizes the pairs $(n,a_{n+1})$.
\begin{verbatim}
def HS2 "?msd_hs2 Ek ($shift_hs2(n,k) & p=k+1)";
\end{verbatim}

Let $A=\{a_i:i\geq 1\}$. At index $i=n+1$, the recurrence for the
second hiccup sequence in Table~\ref{tbl:1} prescribes a gap of $3$
if $n+2\notin A$, a gap of $1$ if $n+2\in A$ and $n-1\notin A$,
and a gap of $2$ if both $n+2$ and $n-1$ lie in $A$.
In the code, we test $n-1\in A$ by asking whether some $u\in A$
satisfies $u+1=n$. This test also applies at $n=0$.

Note that we test the membership of $A$ and not $A_n$ in these predicates.
This is justified since $a_2
 = 4$ and the gaps are positive, so 
$a_{n+1} \geq n + 3$.

\begin{verbatim}
eval test_gap3 "?msd_hs2 An,s,t
  ($HS2(n,s) & $HS2(n+1,t) & ~(Ek $HS2(k,n+2))) => t=s+3";

eval test_gap1 "?msd_hs2 An,s,t
  ($HS2(n,s) & $HS2(n+1,t) & (Ek $HS2(k,n+2))
   & ~(Ej,u ($HS2(j,u) & u+1=n)))
  => t=s+1";

eval test_gap2 "?msd_hs2 An,s,t
  ($HS2(n,s) & $HS2(n+1,t) & (Ek $HS2(k,n+2))
   & (Ej,u ($HS2(j,u) & u+1=n)))
  => t=s+2";
\end{verbatim}

These three cases exhaust the recurrence. All of the above \texttt{eval} lines return \texttt{TRUE}.
Together with $a_1=1$,
they identify $(a_i)_{i\geq 1}$ with the second hiccup sequence.

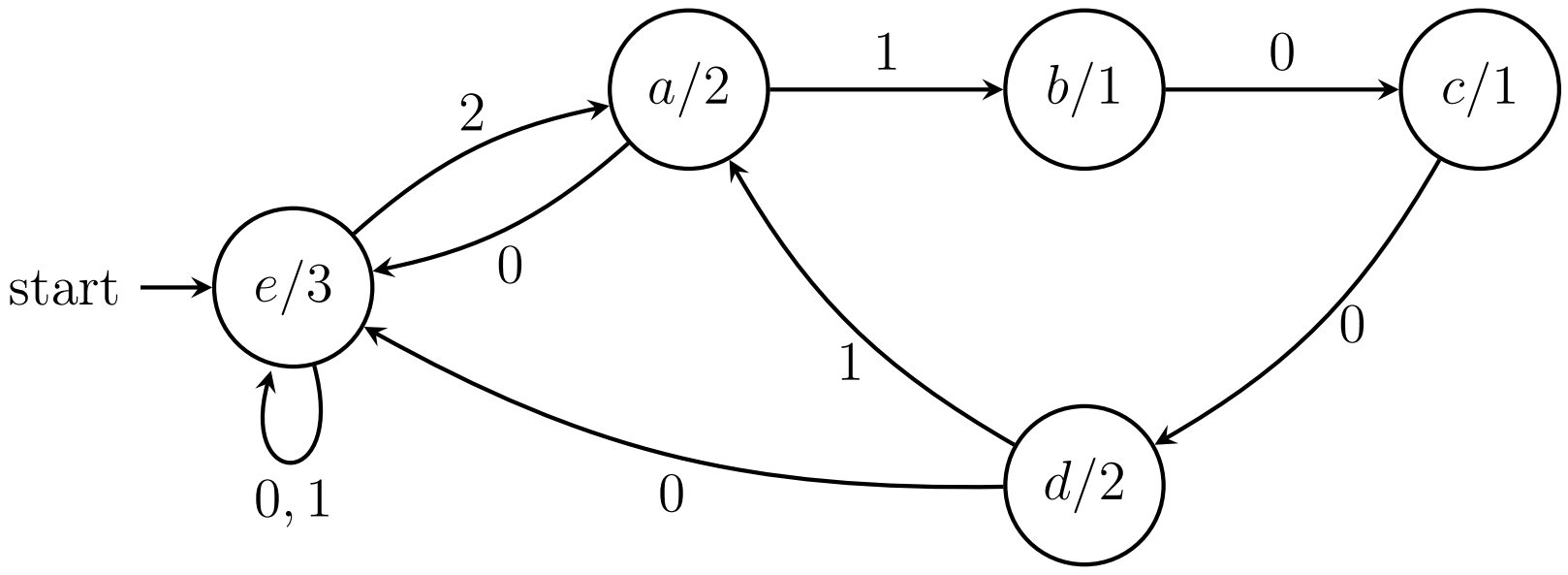
\begin{figure}
\centering
\begin{tikzpicture}[
    scale=0.9,
    transform shape,
    ->, >=stealth, thick,
    every state/.style={draw, circle, minimum size=12mm}
]
\node[state, initial] (e) at (0,0) {$e/3$};
\node[state] (a) at (3,1.5) {$a/2$};
\node[state] (b) at (6,1.5) {$b/1$};
\node[state] (c) at (9,1.5) {$c/1$};
\node[state] (d) at (6,-1.5) {$d/2$};

\path
(e) edge[loop below] node {$0,1$} (e)
    edge[bend left=15] node[above] {$2$} (a)
(a) edge node[above] {$1$} (b)
    edge[bend left=15] node[below] {$0$} (e)
(b) edge node[above] {$0$} (c)
(c) edge[bend left=15] node[right] {$0$} (d)
(d) edge[bend left=15] node[below] {$1$} (a)
    edge[bend left=15] node[below] {$0$} (e);

\end{tikzpicture}
\caption{The Dumont--Thomas prefix automaton for
$a\mapsto eb$, $b\mapsto c$, $c\mapsto d$,
$d\mapsto ea$, $e\mapsto eea$.
Each state is labelled by its letter and the length of its
substitution word, which determines the corresponding gap.}
\label{fig:dt-automaton}
\end{figure}

\begin{remark}\label{rem:12}
The incidence matrix of the substitution on $\{a,b,c,d,e\}$
has characteristic polynomial $(t+1)P(t)$, where
$P(t)=t^4-3t^3+2t^2-2t+1$ is the minimal polynomial of the
dominant Pisot eigenvalue. Since -1 is a root of unity, 
the substitution is weakly irreducible Pisot 
in the sense
of Durand and Petite~\cite[Definition~2.1]{durand2023}.
The corresponding eigenvector $(-1,1,-1,1,0)^{\mathsf T}$
has coordinate sum zero. Hence the contribution of the
eigenvalue $-1$ vanishes when we sum the letter counts to
obtain word lengths. The length sequences $|\sigma^n(z)|$,
and hence the lengths of iterated prefixes used to evaluate
Dumont--Thomas representations, satisfy the recurrence with
Pisot polynomial $P$. The addition relation is therefore
recognized by a finite automaton by
\cite[Theorem~3]{carton2025}.
\end{remark}

\subsection{Hiccup sequence 3}

Hiccup sequence 3 has initial value $a_1=1$ and decision tree
$(((1),1,(3)),-1,(2))$. It begins
\[
1,\ 3,\ 4,\ 7,\ 9,\ 11,\ 14,\ 16,\ 17,\ 19,\ 20,\ 22,\
24,\ 27,\ 29,\ 30,\ 33,\ 35,\ 36,\ 39,\ \ldots
\]
We will prove that its indicator sequence is morphic. It is generated by
\[
a\mapsto b,\quad b\mapsto ccb,\quad c\mapsto ca,\quad
x\mapsto xy,\quad y\mapsto a
\]
with coding $x,a,b\mapsto 1$ and $c,y\mapsto 0$.
The incidence matrix of the restriction to $\{a,b,c\}$ has
characteristic polynomial $(X-2)(X^2+1)$. Although its dominant
eigenvalue is $2$, the fixed point of this restriction beginning
with $c$ is not automatic. Similar examples were studied by
Krawczyk and M\"ullner~\cite{krawczyk2021}. The Dumont--Thomas numeration
system associated with this fixed point is positional by the
criterion of Kreczman, Labb\'e and
Stipulanti~\cite{kreczman2025}.

\begin{theorem}[Krawczyk--M\"ullner \cite{krawczyk2021}]
Let $\sigma$ be a primitive substitution with a nonperiodic
fixed point $\omega$, and let $\rho$ be the return substitution
to the first letter of $\omega$.
Write $M_\rho$ for the incidence matrix of $\rho$, and let
$s$ be the size of the largest Jordan block of $M_\rho$
corresponding to the eigenvalue $0$ (with $s=0$ if
$0$ is not an eigenvalue).

Then $\omega$ is automatic if and only if the vector
\[
\ell_s=\bigl(|\sigma^s(r)|\bigr)_{r\in R}
\]
is a left eigenvector of $M_\rho$, where $R$ is the
set of return words.
\end{theorem}

\begin{proposition}
The fixed point beginning with $c$ of
\[
\sigma:\quad a\mapsto b,\qquad
b\mapsto ccb,\qquad c\mapsto ca
\]
is not automatic.
\end{proposition}

\begin{proof}
The substitution is primitive. Its incidence matrix is
\[
M_\sigma=
\begin{pmatrix}
0&0&1\\
1&1&0\\
0&2&1
\end{pmatrix},
\]
with characteristic polynomial
\[
\det(XI-M_\sigma)=(X-2)(X^2+1).
\]
Thus its dominant eigenvalue is $2$.
The fixed point is
\[
\omega=cabccbcacaccbcabcabcacaccb\cdots.
\]
Every $a$ is preceded by $c$ and followed by either $c$ or $b$.
Every $b$ is preceded by $a$ or $c$ and followed by $c$. As a
consequence, the four return words to $c$ are
\[
A=cab,\qquad B=c,\qquad C=cb,\qquad D=ca.
\]
They give the return substitution
\[
\rho:\quad
A\mapsto ABC,\quad B\mapsto D,\quad
C\mapsto DBC,\quad D\mapsto A.
\]
Its incidence matrix is
\[
M_\rho=
\begin{pmatrix}
1&0&0&1\\
1&0&1&0\\
1&0&1&0\\
0&1&1&0
\end{pmatrix}.
\]
A calculation gives
\[
\det(XI-M_\rho)=X(X-2)(X^2+1).
\]
Hence $0$ is a simple eigenvalue and $s=1$ in the
Krawczyk--M\"ullner criterion.

The lengths of the images of the return words are
\[
\ell_1=
\bigl(|\sigma(A)|,|\sigma(B)|,
      |\sigma(C)|,|\sigma(D)|\bigr)
=(6,2,5,3).
\]
But
\[
\ell_1M_\rho=(13,3,10,6)
\]
is not proportional to \((6,2,5,3)\) and therefore
$\ell_1$ is not a left eigenvector.

It remains to check that $\omega$ is nonperiodic.
Suppose it has least period $p$. The frequency of $c$
is $1/2$, so $p$ is even.
The factor $cc$ occurs in $\omega$, so $\sigma^n(c)\sigma^n(c)$
also occurs in $\omega$ for every $n$. Recall that an integer
$q>0$ is a period of a finite word $u=u_0\cdots u_{N-1}$
if $u_i=u_{i+q}$ whenever $i+q<N$.
Put $L=|\sigma^n(c)|$ and choose $n$ sufficiently large
that $L\geq p$. The square $\sigma^n(c)\sigma^n(c)$ has
periods $p$ and $L$, so the Fine--Wilf theorem implies
that $d=\gcd(p,L)$ is also a period of this square.
Since $d\mid p$ and the square contains at least $p+d$
consecutive letters of $\omega$, we have $\omega_{i+d}=\omega_i$
for $p$ consecutive indices $i$.
As $\omega$ is $p$-periodic, these equalities extend to all
indices, so $d$ is a period of $\omega$.
By minimality of $p$, we obtain $d=p$, hence $p\mid L$.

However, the lengths $L_n=|\sigma^n(c)|$ satisfy
\[
L_{n+3}=2L_{n+2}-L_{n+1}+2L_n,
\qquad L_0=1,\quad L_1=2,\quad L_2=3.
\]
Consequently $L_{2n}$ is odd for every $n$, contradicting
$p\mid L_{2n}$ for sufficiently large $n$.
Thus $\omega$ is not periodic, and the
Krawczyk--M\"ullner criterion shows that
$\omega$ is not automatic.
\end{proof}

\begin{proposition}
The positions of $1$, counted from $1$, in the coded fixed
point beginning with $x$ of
\[
\sigma:\quad a\mapsto b,\qquad
b\mapsto ccb,\qquad c\mapsto ca,\qquad x\mapsto xy,\qquad y\mapsto a
\]
with coding $x,a,b\mapsto 1$ and $c,y\mapsto 0$
give the $(((1),1,(3)),-1,(2))$ hiccup sequence
starting at $a_1=1$.
\end{proposition}

\begin{proof}
Let $\omega=\omega_1\omega_2\cdots$ be the fixed point starting
from $c$ instead of $x$. We put
\[
S=\{i\geq 1:\omega_i\neq c\}.
\]
Every $b$ is an image of $a$ or the final letter
of the image $ccb$ of $b$. In the first case,
since every $a$ is preceded by $c$, it occurs
as the final letter of $cab$. Thus
\[
\omega_i=b\implies\omega_{i-2}=c.
\]

Every $a$ is the final letter of the image $ca$
of $c$. Since all substitution words on $\{a,b,c\}$
end in $a$ or $b$, the letter preceding a block $ca$,
when there is one, is not $c$. Consequently, for $i\geq3$,
\[
\omega_i=a\implies\omega_{i-2}\neq c.
\]

Let $w_i=\sigma(\omega_i)$ be the $i$th substitution block.
Under the coding, every block has the form $0^k1$.
The first block marks the first occurrence of $1$, and each
subsequent block determines the next gap.
For $i\geq 3$, the preceding observations give
\[
w_i=
\begin{cases}
ca,  & i\notin S,\\
b,   & i\in S,\ i-2\in S,\\
ccb, & i\in S,\ i-2\notin S.
\end{cases}
\]
Hence
\[
|w_i|=
\begin{cases}
2, & i\notin S,\\
1, & i\in S,\ i-2\in S,\\
3, & i\in S,\ i-2\notin S.
\end{cases}
\]

Writing $S=\{s_1<s_2<\cdots\}$, we have
$s_1=2$, $s_2=3$, and
\[
s_{i+1}=s_i+|w_{i+1}|.
\]
Since $\omega=c\,\sigma^0(a)\sigma(a)\sigma^2(a)\cdots$,
the fixed point beginning with $x$ is obtained by replacing
the initial $c$ of $\omega$ by $xy$. Under the coding, this
adds a $1$ at position $1$ and shifts all positions in $S$
one place to the right. Thus the new set of positions is
$A=\{1\}\cup(S+1)$, with $a_1=1$ and $a_n=s_{n-1}+1$
for $n\geq2$.

For $n\geq3$, we have
\[
a_{n+1}-a_n=s_n-s_{n-1}=|w_n|.
\]
The formula for $|w_n|$ uses membership of $n$ and $n-2$
in $S$. These tests are equivalent to membership of $n+1$
and $n-1$ in $A$, respectively. Since $a_2=3$ and all gaps
are positive integers, $a_n\geq n+1$ for $n\geq2$. Both tests
can therefore be made in the generated prefix.

The first two gaps are $2$ and $1$. At step $1$, the query
at $2$ is negative. At step $2$, both $3$ and $1$ belong
to the generated prefix. Thus the first two gaps also
satisfy the hiccup rule.
\end{proof}

\subsection{Hiccup sequence 4}

Hiccup sequence 4 has initial value $a_1=1$ and decision tree $(((3),1,(1)),-1,(2))$.
\[
1,\ 3,\ 6,\ 8,\ 10,\ 11,\ 13,\ 16,\ 18,\ 21,\ 22,\ 24,\ 27,\ 29,\ 31,\ 32,\ 34,\ 37,\ 39,\ 41,\ \ldots
\]
Like hiccup sequences 1, 2, and 3, hiccup sequence 4 has a
Dumont--Thomas representation. We use the fixed point beginning
with $e$ of the substitution
\[
e\mapsto ea,\qquad a\mapsto eeb,\qquad b\mapsto c,\qquad
c\mapsto d,\qquad d\mapsto a.
\]
It follows from the argument below that adding $1$ to the integers whose representations
end in $0$ gives hiccup sequence 4. To realize this shift in the
indicator sequence, we adjoin the transient letters $x$ and $y$,
with $x\mapsto xy$ and $y\mapsto a$, and take the fixed point
beginning with $x$. The substitution defining the numeration system
is non-Pisot, so we prove the claim directly, without using
\texttt{Walnut}, following the same approach as for hiccup sequence 3.

\begin{proposition}
The fixed point starting from $x$ of
\[
\sigma:\quad e\mapsto ea,\qquad a\mapsto eeb,\qquad
b\mapsto c,\qquad c\mapsto d,\qquad d\mapsto a,\qquad
x\mapsto xy,\qquad y\mapsto a
\]
with coding $a,b,c,d,x\mapsto 1$ and $e,y\mapsto 0$
gives the $(((3),1,(1)),-1,(2))$ hiccup sequence
starting at $a_1=1$.
\end{proposition}

\begin{proof}
Let $\omega=\omega_1\omega_2\cdots$ be the fixed point starting
from $e$ instead of $x$. We put
\[
S=\{i\geq 1:\omega_i\neq e\}.
\]
Every $b$ is the final letter of $eeb$. Every $c$ is the image
of a $b$, so it occurs as the final letter of $\sigma(eeb)$,
which ends in $eac$. Similarly, every $d$ occurs as the final
letter of $\sigma(eac)$, which ends in $ebd$. Thus, for $i\geq3$,
\[
\omega_i\in\{b,c,d\}\implies\omega_{i-2}=e.
\]

Every $a$ is either the final letter of $ea$ or the image of
a $d$. In the first case, if $i\geq3$, the letter preceding
$ea$ is the last letter of the previous substitution block.
Every substitution block ends in a letter other than $e$.
In the second case, the $a$ occurs as the final letter of
$\sigma(ebd)$, which ends in $aca$. Consequently, for $i\geq3$,
\[
\omega_i=a\implies\omega_{i-2}\neq e.
\]

Let $w_i=\sigma(\omega_i)$ be the $i$-th substitution block.
Under the coding, every block has the form $0^k1$.
For $i\geq3$, the preceding observations give
\[
|w_i|=
\begin{cases}
2, & i\notin S,\\
3, & i\in S,\ i-2\in S,\\
1, & i\in S,\ i-2\notin S.
\end{cases}
\]
Writing $S=\{s_1<s_2<\cdots\}$, we have $s_1=2$, $s_2=5$, and
\[
s_{i+1}-s_i=|w_{i+1}|.
\]

Since $\sigma(e)=ea$, $\sigma(x)=xy$, and $\sigma(y)=a$,
the fixed point beginning with $x$ is obtained from $\omega$
by replacing its initial $e$ by $xy$. Under the coding, this
replaces the initial $0$ by $10$. Thus the positions of the
$1$'s form the set
\[
A=\{1\}\cup\{s+1:s\in S\}=\{a_1<a_2<\cdots\}.
\]
In particular, $a_1=1$, $a_2=3$, and $a_3=6$. The first gap
is $2$ because $2\notin A$, and the second is $3$ because
$3,1\in A$. Note that $a_2=3$ gives $a_i\geq i+1$ so that
the membership tests of $A_n$ and $A$ are equivalent.

For $i\geq3$, we have $a_i=s_{i-1}+1$, so
$a_{i+1}-a_i=s_i-s_{i-1}=|w_i|$. Also,
$i+1\in A$ if and only if $i\in S$, and
$i-1\in A$ if and only if $i-2\in S$. The block lengths
therefore give
\[
a_{i+1}-a_i=
\begin{cases}
2, & i+1\notin A,\\
3, & i+1\in A,\ i-1\in A,\\
1, & i+1\in A,\ i-1\notin A.
\end{cases}
\]
This is precisely the $(((3),1,(1)),-1,(2))$ hiccup rule.
\end{proof}

\begin{remark}
For hiccup sequence 1, the difference $a_n-\lambda n$
stays bounded, where $\lambda$ is the asymptotic slope of the
respective sequence, because the substitution is Pisot~\cite{adamczewski2004}.
For sequence 2, the eigenvalue -1 does not contribute, since the lengths 
$(2, 1, 1, 2, 3)$ of the images of $a, b, c, d, e$ 
are orthogonal to its eigenvector $(-1, 1, -1, 1, 0)$, see Remark~\ref{rem:12}.

For sequence 1, our bounds on this difference 
confirm Kimberling’s conjecture. 
For sequence 4, the difference takes arbitrarily large positive and negative values.

To see this, let $L_k=|\sigma^k(e)|$. The first $L_k$ letters
of the fixed point form the word $\sigma^k(e)$. Applying
$\sigma$ to this prefix gives $L_{k+1}$ letters, so the next
block starts at position $L_{k+1}+1$, counting from $1$. Hence
\[
a_{L_k+1}-\lambda(L_k+1)
  =L_{k+1}-\lambda L_k+1-\lambda.
\]
The Binet expansion of $L_k$ has the form
\[
L_k=C\lambda^k+B\mu^k+O(\rho^k),
\]
where $\mu\approx-1.310260$ and $\rho<1$. The coefficient $B$
is nonzero because it is an algebraic conjugate of $C\neq0$.
The leading term cancels in the difference, giving
\[
L_{k+1}-\lambda L_k=B(\mu-\lambda)\mu^k+O(\rho^k).
\]
Since $\mu<-1$, the error along these indices eventually
alternates in sign and grows in absolute value.

For sequence 3, let $u$ be the prefix of length $m$ of the
fixed point beginning with $c$. The word $\sigma(u)$ consists
of the first $m$ substitution blocks. The next block starts
at position $|\sigma(u)|+1$, counting from $1$. This is
$a_{m+1}$, so
\[
a_{m+1}-2(m+1)=|\sigma(u)|-2|u|-1.
\]
For the prefixes $u=\sigma^k(c)$, this difference stays bounded.
Write $D(u)=|\sigma(u)|-2|u|$. On the letters $a,b,c$, the
values of $D$ are $-1,1,0$, respectively. 
The value $D(u)$ counts the number of $b$'s minus the number
of $a$'s in $u$. For a single letter, applying $\sigma$ twice gives
\[
\sigma^2(a)=ccb,\qquad
\sigma^2(b)=cacaccb,\qquad
\sigma^2(c)=cab.
\]
These words have $D$-values $1,-1,0$, respectively. Thus
applying $\sigma$ twice reverses the sign of the contribution
of each letter. Summing over the letters of $u$ gives
$D(\sigma^2(u))=-D(u)$.
In particular,
$D(\sigma^k(c))$ repeats the values $0,-1,0,1$, and the difference stays bounded.

To obtain larger errors, we use prefixes made up of blocks
from several substitution levels.
Each digit in the DT expansion tells us how many letters to skip
in the current substitution word. Starting at state $c$, the
digit $1$ skips the first letter of $ca$ and selects $a$.
The three zeros then select the first letters of $b$, $ccb$,
and $ca$, respectively:
\[
c\xrightarrow{1}a\xrightarrow{0}b\xrightarrow{0}c\xrightarrow{0}c.
\]
We are back at $c$, ready to repeat the same steps.

Each copy of $1000$ skips just one letter, namely the $c$
before the selected $a$. If $j$ digits remain after that step,
the skipped letter contributes the block $\sigma^j(c)$ to the
prefix. Thus, if $m$ has DT expansion $(1000)^k$, the prefix
of length $m$ consists of the blocks
\[
\sigma^{4k-1}(c)\,\sigma^{4k-5}(c)\cdots\sigma^3(c).
\]
The values of $D(\sigma^r(c))$ repeat every four steps, and
$D(\sigma^3(c))=1$. The exponents in the displayed prefix
are $3,7,\ldots,4k-1$, so each block has $D$-value $1$.
By additivity, the whole prefix has $D$-value $k$.
Hence $a_{m+1}-2(m+1)=k-1$.
Appending two zeros to the expansion increases each exponent
by two. Each block then contributes $-1$, giving an error
of $-k-1$ at the new index.
\end{remark}

\subsection{Sequences 5 and 6}

Hiccup sequences 5 and 6 start at $a_1=2$. For both decision
trees, starting at $a_1=1$ gives the trivial sequence
$1,2,3,\ldots$ under the recursive construction. Their trees are
$(((2),0,(3)),-1,(1))$ and $(((3),0,(2)),-1,(1))$,
respectively. The first terms are
\[
\begin{aligned}
2,\ 5,\ 6,\ 7,\ 10,\ 12,\ 14,\ 15,\ 16,\ 19,\
20,\ 23,\ 24,\ 27,\ 29,\ 31,\ 32,\ 33,\ 36,\ 38,\ \ldots\\[4pt]
2,\ 4,\ 5,\ 7,\ 10,\ 11,\ 13,\ 14,\ 15,\ 17,\
20,\ 21,\ 23,\ 26,\ 29,\ 30,\ 32,\ 33,\ 34,\ 36,\ \ldots
\end{aligned}
\]
For hiccup sequences 5 and 6, let $t=t_1t_2\cdots$ be the
indicator word, with $t_n=1$ if $n$ belongs to the sequence
and $t_n=0$ otherwise. We read the overlapping pairs
$t_1t_2,t_2t_3,\ldots$, as in the $2$-block presentation
\cite[Section~1.4]{lind2021}.

At step $n$, we already know $a_n$. If $t_{n+1}=0$, then
$n+1$ is absent from the sequence, so $a_{n+1}=a_n+1$.
If $t_{n+1}=1$, we also inspect $t_n$ to choose between
gaps $2$ and $3$. We record the gap $g$ by appending
$0^{g-1}1$ after the $1$ at position $a_n$, so the final
$1$ marks $a_{n+1}$. This gives the replacement rules
\[
\begin{array}{c|ccc}
\text{Pair} & 00\text{ or }10 & 01 & 11\\ \hline
\text{Sequence 5} & 1 & 001 & 01\\
\text{Sequence 6} & 1 & 01 & 001
\end{array}
\]
Concatenating these outputs extends each rule $R$ to a continuous
map $\Phi$ on infinite binary words. This is a variable-length
analogue of a sliding block code. Shifting the input once
shifts the output by the length of the first output block.
More precisely, writing $S$ for the shift, we have
\[
\Phi(Su)=S^{|R(u_1u_2)|}\Phi(u).
\]
Since the output length depends only on the first pair and is
always positive, $\Phi$ is a \emph{dill map} in the sense of
Salo and T\"orm\"a~\cite{salo2015}.
Finally, the initial value $a_1=2$ gives the prefix $01$, so
the indicator word satisfies $t=01\,\Phi(t)$.

We can turn the overlapping pair rules into ordinary substitutions
by treating pairs as letters. 
We first read two letters at a time and output one letter,
moving one position at each step. We write $b$ for $01$,
$a$ for $11$, and $c$ for either $00$ or $10$. An initial
$x$ records the first bit and starts the process. For example,
\[
0100111\cdots\quad\longmapsto\quad xbccbaa\cdots.
\]
The coding $x,c\mapsto0$ and $a,b\mapsto1$ recovers the
original word, since each pair letter records its second bit.

We now translate the gap rules into substitutions on these letters.
Each output block follows a $1$ in the indicator word.
Appending $1$ creates the pair $11$, represented by $a$.
Appending $01$ creates the pairs $10,01$, represented by $cb$.
Appending $001$ creates the pairs $10,00,01$, represented
by $ccb$. Thus the pair replacement rules give
\[
\begin{array}{c|cccc}
 & x & a & b & c\\ \hline
\sigma_5 & xb & cb & ccb & a\\
\sigma_6 & xb & ccb & cb & a
\end{array}
\]
The rule $x\mapsto xb$ supplies the initial pair $01$.
Consequently, the fixed points beginning with $x$ of
$\sigma_5$ and $\sigma_6$, under the coding above, give
the indicator words of hiccup sequences 5 and 6.
Both indicator sequences are therefore morphic.

\section{Morphicity of hiccup sequences}

We now turn to the general question of whether the indicator
sequence of a hiccup sequence is morphic. Our aim is to construct
a substitution directly from the decision tree. We distinguish
letters by the membership patterns in a finite window around
their positions. If this window contains enough information to
determine the letters in the corresponding output block, these
blocks define a substitution on a finite alphabet.
The generation of a hiccup sequence can be viewed as a
queue process related to Wang's lag systems~\cite{wang1963}.
It reads a finite membership window, drops one letter
from the head of the queue and appends a block at the end,
retaining a window needed for tests involving earlier
positions. Even relatively simple nonshrinking lag systems
can simulate any Turing machine~\cite{schuurmans2024}.
Thus the connection with lag systems alone does not
establish that hiccup sequences are morphic.

As a first step towards our main theorem, we consider sequences
in which runs of gaps equal to $1$ have bounded length.
Equivalently, there is an integer $L$ such that $1^L$ does
not occur in the indicator sequence.

\begin{proposition}
Let $(a_n)$ be a strictly increasing hiccup sequence defined
by a finite decision tree. Suppose that there is an integer
$L\geq1$ such that every $L$ consecutive gaps contain a gap
greater than $1$. Then its indicator sequence is morphic.
\end{proposition}

\begin{proof}
Write $h_n=a_{n+1}-a_n$, and let $t=t_1t_2\cdots$ be the
indicator sequence. The hypothesis implies that
$a_n-n\to\infty$. 
For sufficiently large $n$, every number tested by the tree
is at most $a_n$. Its membership is therefore already settled:
later terms are larger than $a_n$.
Thus there are integers $K,r\geq1$ such that, for $n\geq K$,
the gap $h_n$ is determined by $t_{n-r}\cdots t_{n+r}$.

Choose $R$ such that
\[
R-r\geq rL.
\]
Choose $N>R$ sufficiently large that
\[
N-R+r\geq K
\qquad\text{and}\qquad
a_N>N.
\]
At each position $n\geq N$, we record the window
\[
W_n=t_{n-R}\cdots t_{n+R}.
\]
We claim that
\[
\sigma(W_n)=W_{a_n}W_{a_n+1}\cdots W_{a_{n+1}-1}
\]
depends only on the window, and not on the index $n$.
These windows form a finite alphabet. 

The input position $n$ produces the binary output block
\[
t_{a_n}\cdots t_{a_{n+1}-1}=10^{h_n-1}.
\]
We call this the central block. To determine $\sigma(W_n)$,
we need the radius-$R$ windows centered at all positions
in this block. For this, it suffices to determine the
central block together with $R$ output letters on either side.

The window $W_n$ determines the output blocks at indices
$n-R+r,\ldots,n+R-r$, since each of these indices has
its full radius-$r$ window inside $W_n$. On either side
of index $n$, there are $R-r$ such input positions.

Divide the positions on each side into disjoint groups
of $L$ consecutive positions, leaving any remainder aside.
Every position produces at least one output letter.
Moreover, the hypothesis ensures that at least one position
in each group produces two or more. Each group therefore
produces at least $L+1$ output letters. Including the
remaining positions, the total output length on either
side is at least
\[
(R-r)+\left\lfloor\frac{R-r}{L}\right\rfloor
\geq (R-r)+r=R.
\]
Here the inequality follows from $R-r\geq rL$.
Thus $W_n$ determines the central block and enough letters
on either side to determine every window in $\sigma(W_n)$.
Equal window-letters have equal images, proving
the claim.

Put $\Omega=W_NW_{N+1}\cdots$. Concatenating the
substitution words gives
\[
\Omega=P\sigma(\Omega),
\qquad P=W_N\cdots W_{a_N-1}.
\]
Since $a_N>N$, the word $P$ is nonempty. Iteration gives
\[
\Omega=P\,\sigma(P)\,\sigma^2(P)\cdots.
\]
This word is morphic, with transient letters supplying
the initial word $P$.

Coding each window by its central membership bit gives
$t_Nt_{N+1}\cdots$. Adding the finite prefix
$t_1\cdots t_{N-1}$ preserves morphicity.
This proves the proposition.
\end{proof}

We now consider what conditions ensure that blocks of $1$'s are bounded.
A simple sufficient condition can be read from a de Bruijn
graph~\cite{debruijn1946}. Suppose that the decision tree tests membership only
at positions among $n-p,\ldots,n+q$. We take the binary words
of length $p+q+1$ as vertices, and label each vertex by the
gap prescribed by the tree. From each vertex, two arrows
lead to the words obtained by deleting the first bit and
appending either $0$ or $1$.

Consecutive membership windows follow a path in this graph.
Thus a run of gaps equal to $1$ follows a path through
vertices labelled $1$. If these vertices contain no directed
cycle, such runs have bounded length. The converse need not
hold, since some paths in the graph may not occur in the
indicator sequence.

For example, consider the tree $(((3),2,(1)),0,(2))$,
where left branches mean membership. Its rule is
\[
h_n=
\begin{cases}
3,&t_n=t_{n-2}=1,\\
1,&t_n=1,\ t_{n-2}=0,\\
2,&t_n=0.
\end{cases}
\]
Here $p=2$ and $q=0$, so the vertices are binary words
of length $3$. Only $001$ and $011$ are labelled $1$.
The only arrow between them is $001\to011$, so there
cannot be three consecutive gaps equal to $1$.

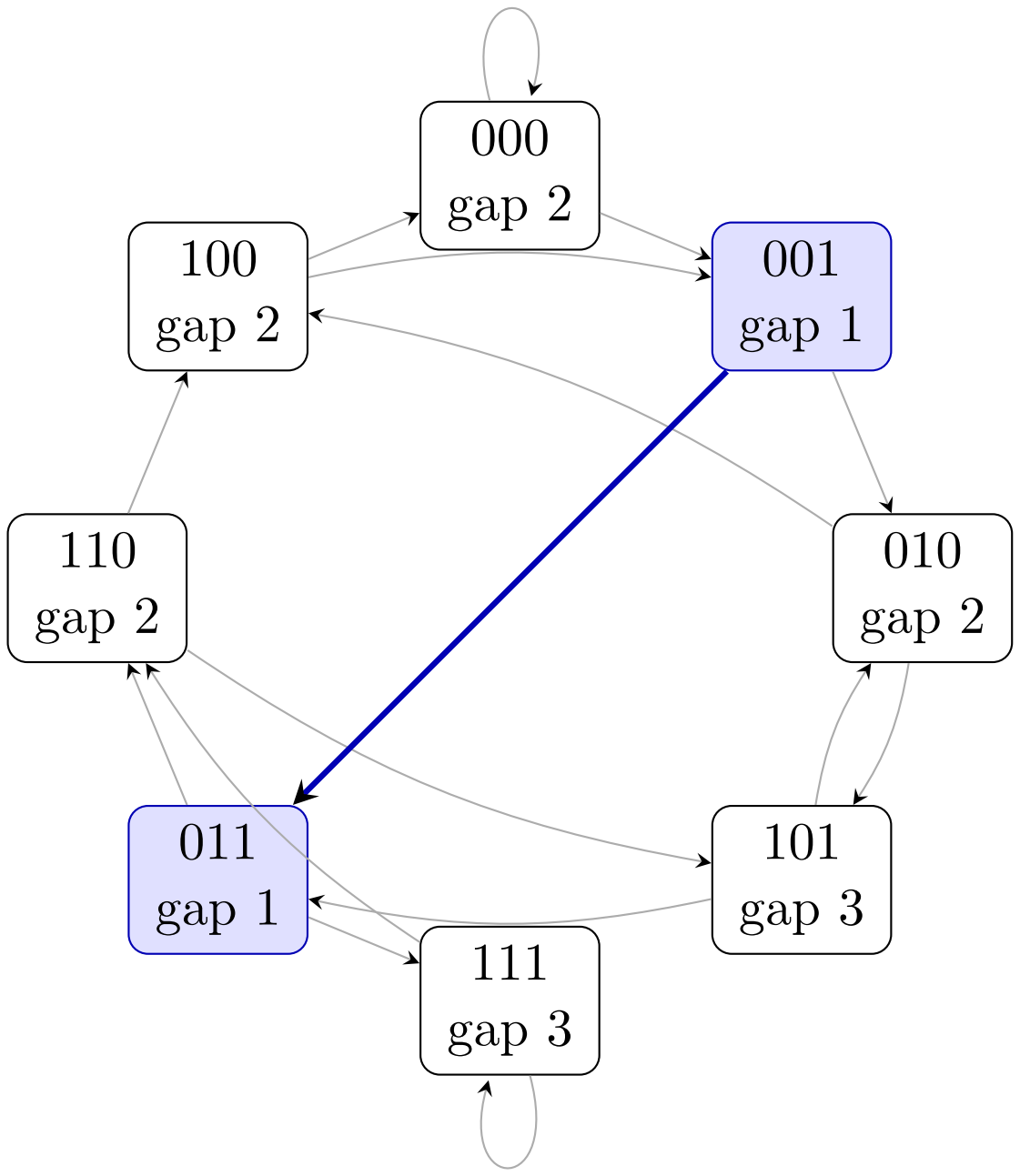
\begin{figure}
\centering
\begin{tikzpicture}[
    >=stealth,
    every node/.style={
        draw, rounded corners, align=center,
        minimum width=13mm, minimum height=9mm,
        font=\small
    },
    ordinary/.style={->, draw=gray!65},
    unit/.style={fill=blue!12, draw=blue!70!black},
    highlight/.style={->, very thick, draw=blue!70!black}
]
\node (000) at (90:3)   {$000$\\gap $2$};
\node[unit] (001) at (45:3)   {$001$\\gap $1$};
\node (010) at (0:3)    {$010$\\gap $2$};
\node (101) at (-45:3)  {$101$\\gap $3$};
\node (111) at (-90:3)  {$111$\\gap $3$};
\node[unit] (011) at (-135:3) {$011$\\gap $1$};
\node (110) at (180:3)  {$110$\\gap $2$};
\node (100) at (135:3)  {$100$\\gap $2$};

\path[ordinary]
    (000) edge[loop above] (000)
          edge (001)
    (001) edge (010)
    (010) edge[bend right=12] (100)
          edge[bend left=12] (101)
    (011) edge (110)
          edge (111)
    (100) edge (000)
          edge[bend left=12] (001)
    (101) edge[bend left=12] (010)
          edge[bend left=12] (011)
    (110) edge (100)
          edge[bend right=12] (101)
    (111) edge[loop below] (111)
          edge[bend left=12] (110);

\path[highlight]
    (001) edge (011);
\end{tikzpicture}
\caption{The de Bruijn graph for the membership window
$t_{n-2}t_{n-1}t_n$. Vertices prescribing gap $1$ and
the arrow between them are highlighted.}
\label{fig:hiccup-debruijn}
\end{figure}

\begin{theorem}
Let $(a_n)$ be a strictly increasing hiccup sequence defined
by a finite decision tree. If the vertices labelled $1$ in
its de Bruijn graph contain no directed cycle, then its
indicator sequence is morphic.
In particular, this holds if there are two distinct offsets
$u,v$ such that every path to a leaf labelled $1$ requires
membership at $n-u$ and nonmembership at $n-v$.
\end{theorem}

\begin{proof}
If only finitely many gaps exceed $1$, the indicator sequence
is eventually constant and hence morphic. Otherwise,
$a_n-n\to\infty$, so sufficiently far along the sequence the
membership tests agree with the full indicator sequence.
In this tail, a run of gaps equal to $1$ follows a path through
vertices labelled $1$. Since these vertices contain no directed
cycle, such runs have bounded length. A run that starts before
the tail can exceed this bound by at most the length of the
finite initial segment. The preceding proposition therefore
applies.

For the final assertion, put $d=|u-v|$. A path through
$d+1$ vertices labelled $1$ would require the same
membership bit to be both $0$ and $1$. Thus no directed
cycle can occur among these vertices.
\end{proof}

When the runs of gap $1$ are unbounded the window argument fails, because a long run of ones is
read without any expansion. 
For example, the complement of the triangular numbers
is the hiccup sequence starting at $a_1=2$ with rule
\[
h_n=
\begin{cases}
1,&n\in A,\\
2,&n\notin A.
\end{cases}
\]
Its indicator sequence is
\[
t=01\,011\,0111\,01111\cdots.
\]

The decision tree tests only membership at $n$, so its
de Bruijn graph has two vertices. The vertex $1$ is
labelled by gap $1$ and has a loop. Indeed, the runs
of $1$'s in $t$, and hence the runs of unit gaps,
have unbounded length.
\begin{figure}
\centering
\begin{tikzpicture}[
    >=stealth,
    every node/.style={
        draw, circle, align=center,
        minimum size=16mm
    }
]
\node (zero) at (0,0) {$0$\\gap $2$};
\node[fill=blue!12,draw=blue!70!black]
    (one) at (4,0) {$1$\\gap $1$};

\path[->]
    (zero) edge[loop left] (zero)
           edge[bend left=18] (one)
    (one)  edge[bend left=18] (zero);
\path[->,very thick,blue!70!black]
    (one) edge[loop right] (one);
\end{tikzpicture}
\caption{The de Bruijn graph for the complement of the
triangular numbers. The highlighted loop indicates that
the hiccup sequence has arbitrarily long blocks of gap 1.}
\label{fig:triangular-debruijn}
\end{figure}
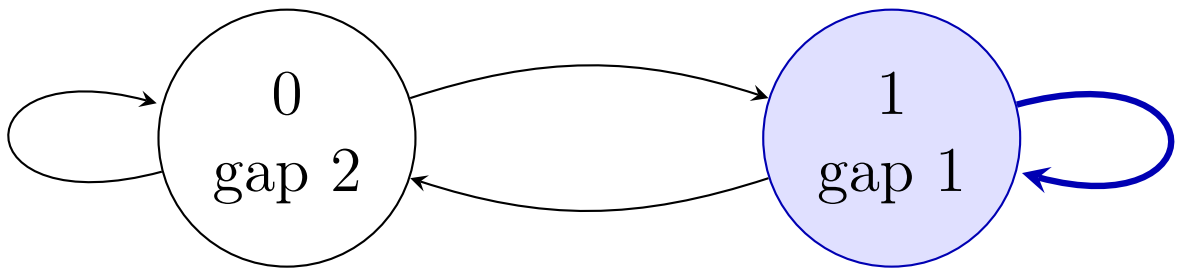
The condition in our theorem fails for this sequence, but it is morphic.
It is obtained from the fixed
point beginning with $x$ of
\[
x\mapsto xy,\qquad y\mapsto011,\qquad
0\mapsto01,\qquad1\mapsto1,
\]
by coding $x\mapsto0$ and $y\mapsto1$, and retaining
the binary letters.

\begin{example}
\label{ex:clock}
The acyclicity hypothesis in our morphicity theorem cannot be
dropped. The following hiccup sequence has a non-morphic
indicator word. We defer the proof to a forthcoming paper.

The sequence has initial value $a=3$ and decision tree
\[
T=\bigl(((1),-1,(2)),4,((1),1,(2))\bigr).
\]
If $n-4$ is a term, the gap is $1$ exactly when $n+1$
is a term. Otherwise, the gap is $1$ exactly when $n-1$
is a term. In both cases, the gap is $2$ when the
condition fails. The sequence begins
\[
3,5,7,9,10,12,13,15,16,17,18,19,21,23,24,26,27,28,29,31,\ldots.
\]
It is \seqnum{A403092} in the OEIS.

One can show that the indicator word contains arbitrarily
long blocks of consecutive $1$'s. The blocks evolve by
shrinking and merging. A shrinking block acts as a clock:
its length counts down until a merger produces a longer
block, which then begins to shrink in turn.
\end{example}

\section{The even Dumont--Thomas numbers}

In a Dumont--Thomas numeration system, we call a number \emph{even}
if its representation ends in $0$. 
Do the even numbers, listed in increasing order, form a hiccup
sequence? Dmitry S.~I.~\cite{dmitry-even-dt}, with the assistance
of Arena.ai Agent Mode, gave a counterexample. We adapt his
construction to obtain a counterexample in a positional
Dumont--Thomas system.

\begin{example}[A counterexample in a positional Dumont--Thomas system]\label{rem:dmitry}
    Consider the substitution
\[
\sigma(a)=ac,\qquad \sigma(b)=d,\qquad \sigma(c)=ab,\qquad \sigma(d)=aad,
\]
and its fixed point $u=\sigma^\omega(a)$. Only the letter $a$ occurs in a non-final position of a
substitution word, so the numeration system is positional by the criterion of Kreczman, Labb\'e
and Stipulanti, with place values $|\sigma^j(a)| = 1, 2, 4, 7, 14, 28, 57, \ldots$.

We have $\sigma^3(a)=acaba\,c\,d$ and $\sigma^3(c)=acaba\,a\,d$,
two words that differ in a single position. At that position,
$\sigma^3$ swaps $a$ and $c$. Thus, by induction, $\sigma^{3k}(a)$
and $\sigma^{3k}(c)$ have the form $L_k x_k R_k$ and $L_k y_k R_k$,
where $(x_k,y_k)=(a,c)$ for even~$k$ and $(x_k,y_k)=(c,a)$ for odd~$k$. Applying $\sigma^{3k}$ to the two displayed words gives
\[
L_{k+1}=\sigma^{3k}(acaba)L_k,\qquad
R_{k+1}=R_k\sigma^{3k}(d).
\]
The lengths of $L_k$ and $R_k$ tend to infinity. Both words occur in $u$, and so do their images
under $\sigma$, as unions of substitution blocks. Since $|\sigma(a)|=|\sigma(c)|=2$, the block starts
in $\sigma(L_k x_k R_k)$ and $\sigma(L_k y_k R_k)$ coincide. Let $m_k$ and $n_k$ be the positions of
the second letters of the blocks $\sigma(x_k)$ and $\sigma(y_k)$. The indicator of the even numbers
agrees on windows of radius at least $\min(|\sigma(L_k)|,|\sigma(R_k)|)$ about $m_k$ and $n_k$.
The second letter is $c$ in $\sigma(a)=ac$ and $b$ in $\sigma(c)=ab$, so the two gaps are
$|\sigma(c)|=2$ and $|\sigma(b)|=1$. A finite hiccup rule can inspect only finitely
many offsets from its input index. For large $k$ it sees the
same answers at $m_k$ and $n_k$, although it must return
different gaps.
\end{example}

The example shows that positionality alone does not guarantee
a hiccup rule for the even numbers. Since the substitution in
the example is non-Pisot, it is natural to ask whether adding
the Pisot condition is enough.

\begin{quote}
Do the even numbers in every positional Pisot
Dumont--Thomas system form a hiccup sequence?
\end{quote}

Positionality is not necessary for the even numbers to form
a hiccup sequence. For example, the silver mean substitution
$a\mapsto abb$, $b\mapsto ab$ gives a non-positional system
whose even numbers form a hiccup sequence. Including $0$,
they are obtained by subtracting $2$ from each term of
\seqnum{A080652}.
\medbreak

We have already seen that the even Zeckendorf numbers form a hiccup
sequence with decision tree
$\bigl((2),0,(1)\bigr)$.
A natural next example comes from standard Tribonacci numeration,
with place values $1,2,4,7,\ldots$ and binary representations
containing no $111$. We call the positive integers whose
representations end in $0$ the \emph{even Tribonacci numbers}.
They are the positive terms of \seqnum{A278039}:
\[
a_1,a_2,\ldots=2,4,6,7,9,11,13,15,17,19,20,22,\ldots.
\]
Together with $0$, they are the positions of $0$, counted from
$0$, in the fixed point of $0\mapsto01$, $1\mapsto02$,
$2\mapsto0$ beginning with $0$.

A search through the first million gaps gave the tree
\[
T_{\mathrm{exp}}
=\bigl(\bigl(((2),5,(1)),-5,((2),-2,(1))\bigr),3,(2)\bigr).
\]
We check it with \texttt{Walnut}. The predicate
\texttt{shifttrib(n,s)} holds when the representation of $s$
is obtained by appending $0$ to that of $n$, so $s=a_n$
for $n\ge 0$, with $a_0=0$. We first check that the gaps are $1$ or $2$
and define membership in the generated prefix.

\begin{verbatim}
eval testgaps "?msd_trib An,s,t
  (1<=n & $shifttrib(n,s) & $shifttrib(n+1,t)) =>
  (t=s+1 | t=s+2)";

def member "?msd_trib Ej (j<=n & $shifttrib(j,x))";
\end{verbatim}

The predicate \texttt{treeone} describes the two branches that give gap $1$. We include
$a_0=0$. The automaton \texttt{shifttrib} accepts the pair $(0,0)$, since appending $0$ to a
representation of $0$ gives a representation of $0$. The generated prefix at step $n$ is therefore
$\{a_0,\ldots,a_n\}$. This matters at $n=3$. The root tests whether $0$ belongs to
$\{0,2,4,6\}$. It does, so the tree goes on to find that $8$ and $5$ are absent and returns the
leaf $1$, which is the gap $7-6$. Without $a_0$ the root test fails at $n=3$ and the tree
returns $2$.

\begin{figure}[ht]
\centering
\begin{tikzpicture}[
    >=stealth,
    vertex/.style={
        draw, rounded corners, thick,
        minimum width=15mm, minimum height=8mm,
        font=\ttfamily\small
    },
    ordinary/.style={->,thick},
    carry/.style={->,thick,dashed}
]
\node[vertex] (v0)  at (0,0)       {0000};
\node[vertex] (v1)  at (2,0)       {0001};
\node[vertex] (v2)  at (4,0)       {0010};
\node[vertex] (v3)  at (6,0)       {0011};
\node[vertex] (v4)  at (6,-1.5)    {0100};
\node[vertex] (v5)  at (4,-1.5)    {0101};
\node[vertex] (v6)  at (2,-1.5)    {0110};
\node[vertex] (v7)  at (0,-1.5)    {1000};
\node[vertex] (v8)  at (0,-3)      {1001};
\node[vertex] (v9)  at (2,-3)      {1010};
\node[vertex] (v10) at (4,-3)      {1011};
\node[vertex] (v11) at (6,-3)      {1100};
\node[vertex] (v12) at (6,-4.5)    {1101};

\foreach \i/\j in {0/1,1/2,2/3,3/4,4/5,5/6,6/7,7/8,8/9,9/10,10/11,11/12}{
    \draw[ordinary] (v\i) -- (v\j);
}

\draw[carry] (v6.north) -- (v0.south east);
\draw[carry] (v10.south)
    -- (4,-3.8) -- (-1.3,-3.8)
    -- (-1.3,0) -- (v0.west);
\draw[carry] (v12.south)
    -- (6,-5.3) -- (-2,-5.3)
    -- (-2,0.9) -- (0,0.9) -- (v0.north);
\end{tikzpicture}
\caption{Four-digit Tribonacci suffixes under addition of $1$.
Dashed edges indicate carries into the preceding prefix.
The only edges joining two vertices ending in $0$ leave
$0110$.}
\label{fig:trib-suffix}
\end{figure}
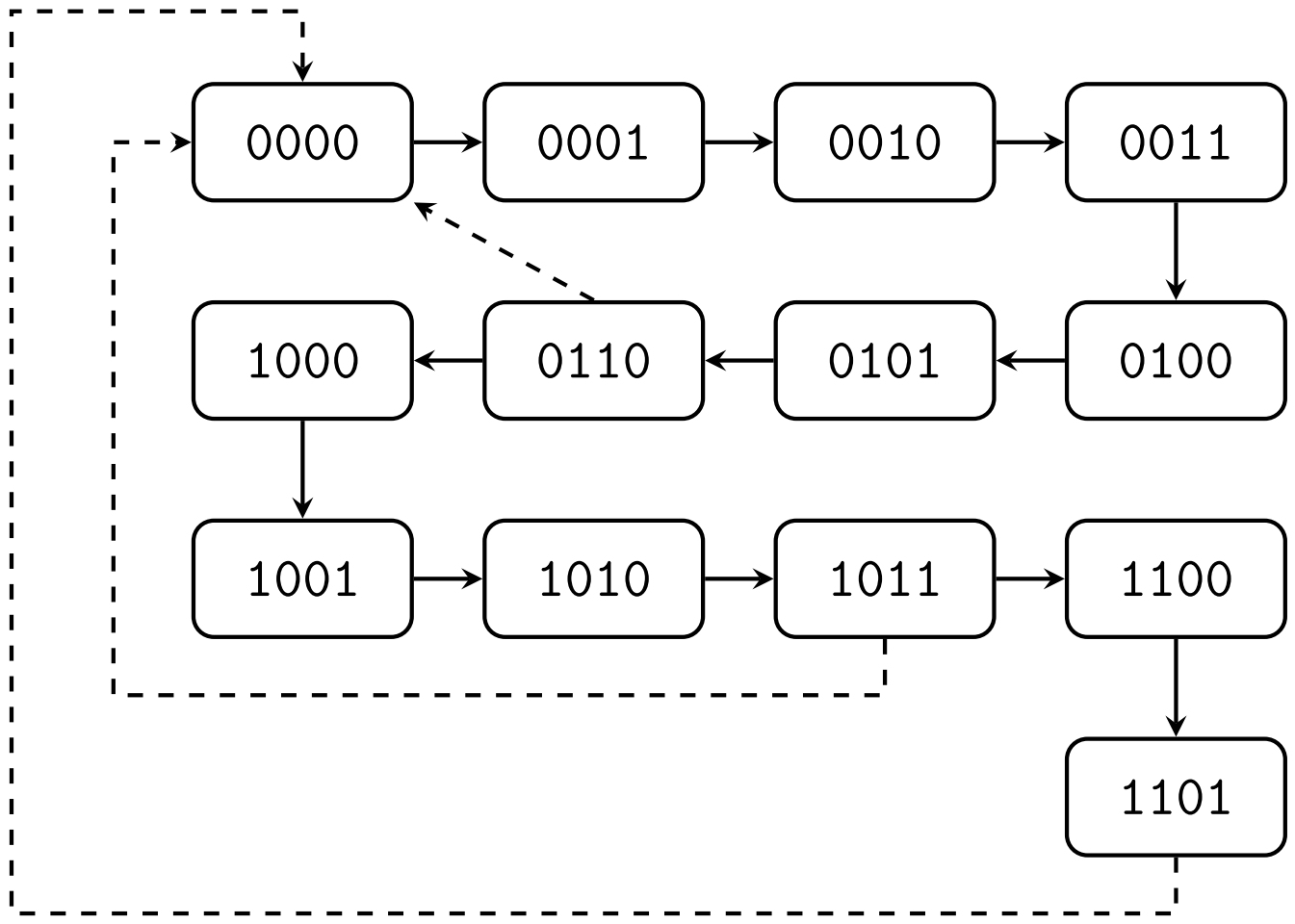

\begin{verbatim}
def treeone "?msd_trib
  (Ex (x+3=n & $member(n,x))) &
  (($member(n,n+5) & ~(Ey (y+5=n & $member(n,y)))) |
   (~$member(n,n+5) & ~$member(n,n+2)))";

eval verifytree "?msd_trib An,s,t
  ($shifttrib(n,s) & $shifttrib(n+1,t)) =>
  ($treeone(n) <=> (t=s+1))";
\end{verbatim}
\noindent Both checks return \texttt{TRUE}, so $T_{\exp}$ generates the even Tribonacci numbers from $a_0=0$.
\medbreak
The suffix graph in Figure~\ref{fig:trib-suffix} shows
when the gap is $1$. The ordinary edges follow the
four-digit suffixes in numerical order. The dashed edges
show where a carry takes the suffix back to $0000$.

The only way to go from one even Tribonacci number to another in a
single step is to leave $0110$. 
Thus the gap after $a_n$
is $1$ exactly when its representation ends in $110$.
Since the representation of $a_n$ is obtained by appending
$0$ to that of $n$, this is equivalent to saying that the
representation of $n$ ends in $11$.

The Tribonacci substitution belongs to a family with a simple
description. For $L\geq2$, put
\[
\sigma_L(a)=a^{L-1}c,\qquad
\sigma_L(c)=a^{L-1}b,\qquad
\sigma_L(b)=a.
\]
The case $L=2$ is Tribonacci, up to exchanging $b$ and $c$.
For every $L\geq2$, the fixed point of $\sigma_L$ is an
Arnoux--Rauzy word with directive word
$(a^{L-1}c^{L-1}b^{L-1})^\infty$; see
\cite[Sections~3 and~5]{glen2009}.
The gaps between consecutive even Dumont--Thomas numbers
are the lengths of the substitution blocks. Since
$|\sigma_L(b)|=1$ and $|\sigma_L(a)|=|\sigma_L(c)|=L$,
the only gaps are $1$ and $L$.

The Dumont--Thomas system for $\sigma_L$ is positional
by the criterion of Kreczman, Labb\'e, and Stipulanti~\cite{kreczman2025}.
Indeed, $a$ is the only letter that occurs before the
last letter of a substitution image. The place values
are therefore $U_j=|\sigma_L^j(a)|$.
For $L=3$, the substitution is recorded in \seqnum{A101168},
with $b$ and $c$ exchanged, and its place values are
$1,3,9,25,\ldots$. For $L=5$, the place values are
\[
1,5,25,121,589,2865,\ldots,
\]
with generating function $(1+x+x^2)/(1-4x-4x^2-x^3)$.
These are the terms of \seqnum{A275906}, where $U_j$ counts
maximal matchings in a chain of $j$ hexagons joined at
vertices, with adjacent cut vertices at distance one~\cite{doslic2021}.

\begin{proposition}
For $\sigma_L$, the smallest symmetric membership window
that determines the next gap has radius $R=L^2(L-1)$.
Consequently, the even Dumont--Thomas numbers for $\sigma_L$
admit a hiccup rule from a finite initial segment.
\end{proposition}

\begin{proof}
Let $u=u_0u_1\cdots=\sigma_L(u)$ be the fixed point beginning
in $a$. The even Dumont--Thomas numbers $a_0,a_1,\ldots$,
with $a_0=0$, are the starting positions of the blocks
$\sigma_L(u_n)$. Their gaps are the block lengths:
\[
a_{n+1}-a_n=|\sigma_L(u_n)|
=
\begin{cases}
1, & u_n=b,\\
L, & u_n=a\text{ or }c.
\end{cases}
\]
There are only two gaps, so it suffices to locate the
letters $b$ in $u$.

The membership indicator $t$ has a $1$ at the start of
each substitution block. We call a pair $11$ in $t$ a
\emph{marker}. A marker starts at $a_i$ exactly when
$u_i=b$, because $\sigma_L(b)=a$ is the only block of
length $1$. To decide the gap at step $n$, we use markers
near position $n$ to determine whether $u_n=b$. We first
find the blocks from one marker to the next, then locate
the $b$'s in those blocks. This gives the marker positions
to check in the decision tree.

Write $X=\sigma_L^2(a)=X^-b$. The word $X$ has length $L^2$
and ends in its only $b$, while $\sigma_L^2(b)$ and
$\sigma_L^2(c)$ contain no $b$. Consecutive occurrences of
$a$ in $u$ delimit a factor $ava$, where
$v\in\{\varepsilon,b,c\}$. Its image under $\sigma_L^2$ is
\[
X^-b\,\sigma_L^2(v)\,X^-b.
\]
Since every $b$ arises at the end of a copy of $X$, the
return words to $b$ are
\[
r_v=b\,\sigma_L^2(v)\,X^-,
\qquad v\in\{\varepsilon,b,c\}.
\]
Their images
\[
B_v=\sigma_L(r_v)
   =a\,\sigma_L^3(v)\,\sigma_L(X^-)
\]
are the blocks from the start of one marker up to,
but excluding, the start of the next.

The final part $\sigma_L(X^-)$ is obtained from
$X^{L-1}\sigma_L^2(c)$ by deleting the last letter $a$.
It has length $L^3-L$, and its $b$'s occur at offsets
$kL^2-1$ from its start, for $1\leq k\leq L-1$.
The middle part $\sigma_L^3(v)$ is empty for
$v=\varepsilon$, is $X$ for $v=b$, and is
$X^{L-1}\sigma_L^2(b)$ for $v=c$. Put $R=L^2(L-1)$.
Since $|\sigma_L^2(b)|=L$, we obtain the following table.
Positions are measured from the left marker, and
$1\leq k\leq L-1$ unless otherwise indicated.
\[
\begin{array}{c|c|l}
v & |B_v| & \text{Positions of }b\\ \hline
\varepsilon & L^3-L+1 & kL^2\\
b & L^3+L^2-L+1 & kL^2\quad(1\leq k\leq L)\\
c & 2L^3-L^2+1 & kL^2,\quad R+L+kL^2
\end{array}
\]

In every row there is a $b$ at distance $kL^2$ after
the left marker, for $1\leq k\leq L-1$. Thus, for example,
a marker at $n-L^2$ tells us that $u_n=b$. To cover the
$b$'s in the final part, we measure back from the right
marker. Their distances are
\[
(L^3-L)-(kL^2-1)=(L-k)L^2-L+1.
\]
As $k$ runs from $1$ to $L-1$, so does $L-k$. The same
backward distances apply before the first marker,
since the prefix there is also $\sigma_L(X^-)$.

It follows that $u_n=b$ exactly when a marker starts at
one of the positions
\[
n-kL^2
\qquad\text{or}\qquad
n+kL^2-L+1,
\qquad 1\leq k\leq L-1.
\]
Indeed, the table accounts for every $b$ between markers.
Conversely, every distance tested is at most $R$, and
consecutive markers are more than $R$ apart. A marker
found by either test therefore puts $n$ at the indicated
position in the adjacent block. The candidate positions
are spaced by $L^2$ on each side, and the furthest one is
$R=(L-1)L^2$ steps away.

Enumerate the candidate offsets as $d_1,\ldots,d_{2L-2}$.
In our tree notation a node labelled $j$ tests membership
of $n-j$. Put $T_{2L-1}=(L)$ and define
\[
T_i=\bigl(((1),-d_i-1,T_{i+1}),-d_i,T_{i+1}\bigr),
\qquad i=2L-2,\ldots,1.
\]
The tree $T_1$ checks the candidate markers in turn.
If both $n+d_i$ and $n+d_i+1$ are members, it returns
$1$. If no candidate gives a marker, it returns $L$.
All tested positions are within distance $R$ of $n$.

For the lower bound, take a block in the row $v=c$.
At offsets $R$ and $R+L$ from its left marker, the gaps
are $1$ and $L$, respectively. Both windows of radius
$R-1$ lie between the second bit of the left marker and
the first bit of the right marker. The membership bits
in this part have period $L$, since the intervening
blocks all have length $L$. The centers differ by $L$, so the two windows are identical. 
Such blocks occur arbitrarily far along $u$,
since $c$ occurs infinitely often and is flanked by
$a$'s. Hence no smaller symmetric window suffices.

Finally, gaps of size $L$ occur infinitely often, so
$a_n-n\to\infty$. For all sufficiently large $n$, every
position tested by $T_1$ lies between $0$ and $a_n$.
The tree therefore gives a hiccup rule from a finite
initial segment.
\end{proof}

\begin{remark}
Can \texttt{Walnut} find a membership window without knowing
its radius in advance? In principle it can.
Include $a_0=0$, let $t$ be the indicator of
$\{a_0,a_1,\ldots\}$, and put $g(n)=a_{n+1}-a_n$.
A window of radius $R$ determines the gap if two identical
windows centered at $m,n\geq R$ give the same gap. Thus we ask
whether
\[
\exists R\ \forall m,n\geq R,\qquad
\left(\forall i\leq 2R,\quad t(m-R+i)=t(n-R+i)\right)
\ \Longrightarrow\ g(m)=g(n).
\]
All variables range over the nonnegative integers. For the even
numbers in a Dumont--Thomas numeration system, the final digit
gives $t(n)$ and the terminal letter gives $g(n)$, the length
of its substitution image. If the system satisfies the hypotheses
of Carton et al.~\cite{carton2025}, addition is also recognized
by an automaton, so the sentence can be decided in \texttt{Walnut}.
However, for the even Tribonacci numbers, the automaton for comparing
windows of variable radius became too large for us to complete
the computation. 
\end{remark}

\section{Conclusion}

A hiccup rule uses a finite decision tree to determine the
next gap from the terms already generated. We constructed
substitutions for six examples with gap set $\{1,2,3\}$.
More generally, we proved that the indicator word is morphic
if the vertices prescribing gap $1$ in the associated
de Bruijn graph induce an acyclic subgraph. 
Example~\ref{ex:clock} shows that the acyclicity condition cannot be dropped. 
It remains open which decision trees give morphic indicator words.

We also considered the converse problem of obtaining a
hiccup rule from a substitution. The integers whose
Dumont--Thomas representations end in $0$ mark the starts
of substitution blocks, so their gaps are the lengths of
those blocks. The difficulty is to recover the next block
length from membership tests alone. We constructed decision
trees for Tribonacci and for a family of Arnoux--Rauzy
substitutions. In that family, the offsets needed by a tree
can grow arbitrarily large, even though there are only two
gap sizes. The even numbers need not form a hiccup sequence, even in a positional system. It remains open whether they do in every positional Pisot Dumont--Thomas system.

\paragraph{Use of AI.}
We used ChatGPT (OpenAI) and Claude (Anthropic) 
to explore examples, develop and
refine arguments, and edit the manuscript. The authors
take responsibility for the mathematical claims and the
final text.

\bibliographystyle{siam}
\bibliography{gen_hiccup}

\bigskip
\hrule
\bigskip
\noindent \textit{2020 Mathematics Subject Classification.}
Primary 11B85. Secondary 68R15, 11A63.

\noindent \emph{Keywords.}
Hiccup sequences, morphic words, decision trees,
Dumont--Thomas numeration, Tribonacci word.
\bigskip
\hrule
\bigskip

\end{document}